\documentclass[12pt, a4paper]{amsart} 

\usepackage[utf8]{inputenc}

\usepackage{amsthm,amscd}
\usepackage{dsfont}
\usepackage{euscript}
\usepackage[usenames]{color}
\usepackage{amsmath}
\usepackage{amsfonts}
\usepackage{amssymb}
\usepackage{graphicx}
\usepackage[all]{xy}
\usepackage{amscd}
\usepackage{IEEEtrantools}
\usepackage{stmaryrd}
\usepackage{commath}
\usepackage{tikz}
\usepackage{todonotes}
\usepackage[colorlinks=true,linktocpage=true,pagebackref=true, citecolor=red,linkcolor=blue]{hyperref}
\usepackage[shortlabels]{enumitem}
\usepackage{caption}
\usepackage{subfigure}
\usepackage{hyperref}
\usepackage{float}
\setlist{topsep=-1pt}

\usepackage{tikz-cd}

\makeatletter
\newcommand{\hlabel}[1]{%
   \protected@write \@auxout {}%
         {\string \newlabel {#1}{{\theteorema}{\thepage}{}{#1}{}} }%
   \hypertarget{#1}{}
}
\makeatother

\newtheorem{thm}{Theorem}[section]
\newtheorem{introthm}{Theorem}

\theoremstyle{definition} \newtheorem{defi}[thm]{Definition}
\theoremstyle{definition} 
\newtheorem{prop}[thm]{Proposition}

\newtheorem{lema}[thm]{Lemma}
\theoremstyle{definition} \newtheorem{rmk}[thm]{Remark}
\newtheorem{coro}[thm]{Corollary}
\theoremstyle{definition} \newtheorem{ex}[thm]{Example}
\theoremstyle{definition} 

\newtheorem{remark}[thm]{Remark}

\newcommand\MHS[1]{\mathbf{MHS}}
\newcommand\Var[1]{\mathbf{Var}_{#1}}
\newcommand\K[1]{\mathrm{K}#1}

\newcommand{\Z}{\mathbb{Z}}
\newcommand{\N}{\mathbb{N}}
\newcommand{\Q}{\mathbb{Q}}

\newcommand{\C}{\mathbb{C}}
\newcommand{\pP}{\mathbb{P}}
\newcommand{\aA}{\mathbb{A}}
\newcommand{\GG}{\mathbb{G}}
\newcommand{\LL}{\mathbb{L}}

\newcommand{\Id}{\operatorname{Id}} 
\newcommand{\Hom}{\operatorname{Hom}}

\newcommand{\id}{\operatorname{id}}
\newcommand{\gr}{\operatorname{gr}}

\newcommand{\SL}{\mathrm{SL}}
\newcommand{\GL}{\mathrm{GL}}
\newcommand{\PGL}{\mathrm{PGL}}

\newcommand{\tr}{\mathrm{tr}}
\newcommand{\pt}{\mathrm{pt}}
\newcommand{\q}{q}

\newcommand{\Ind}{\operatorname{Ind}}
\newcommand{\Res}{\operatorname{Res}}

\newcommand{\Kvar}{\mathrm{K}\mathbf{Var}}
\newcommand{\KVar}{\mathrm{K}_0(\mathbf{Var}_k)}

\title{Strong motivic representation stability of configuration spaces of fibers}

\author{Alejandro Calleja}
\address{Instituto de Ciencias Matemáticas, Consejo Superior de Investigaciones Científicas, Nicolás Cabrera, 15, Madrid, 28049, Madrid, Spain}
 \address{Departamento de Álgebra, Geometría y Topología, Facultad de Ciencias Matemáticas, Universidad Complutense de Madrid, Plaza de las Ciencias, Madrid, 28040, Madrid, Spain}
  \email{alejac03@ucm.es}

\author{M\'arton Hablicsek}
\address{Mathematics Institute, Leiden University, Niels Bohrweg 1, 2333 CA Leiden, Netherlands}
\email{hablicsekhm@math.leidenuniv.nl}

\date{\today}


\begin{document}

\begin{abstract}
    In this paper, we introduce the configuration space of fibers $C_n(X,B)$ as a generalization of the usual ordered configuration space of points. We study the limiting equivariant behavior of the virtual class of these spaces  equipped with the actions of symmetric groups. To do so, we introduce the notion of strong motivic representation stability. We prove that, under mild hypothesis, the sequence $\{C_n(X,B)\}_n$ of configuration spaces of fibers satisfies this property if and only if the sequence $\{X^n\}_n$ does so. In particular, both sequences satisfy strong motivic representation stability whenever the virtual class of $X$ is a monic polynomial in the Lefschetz motive. We have several applications, for instance, we establish strong motivic representation stability of configuration spaces of orbits of connected complex reductive groups acting on themselves by conjugation
\end{abstract}

\maketitle

\section{Introduction}

Let $f:X\to B$ be a map of varieties. We define the configuration space of fibers
\[C_n(X,B)=\{(x_1,...,x_n)\in X^n : f(x_i)\ne f(x_j) \mbox{ for }i\ne j\}.\]
In the case when $f$ is the identity, we obtain the ordered configuration space of $X$.

Another remarkable case is when there is an action of an algebraic reductive group $G$ on an affine variety $X$ and the map is the GIT quotient $f:X\to X\sslash G$. We note that this quotient map is a categorical quotient and the configuration space of fibers corresponding to this map is the \emph{configuration space of orbits}, $C_n(X,X\sslash  G)$ introduced in \cite{merino1997orbit} to study coverings of configuration spaces. Although this kind of configuration spaces has not been studied as widely as the classical configuration spaces of points, they have interesting applications to the study of character varieties. In particular, in \cite{gonzalez2023representation} they are used to describe the variety 
$$\Hom(\Gamma_{n,m},\SL_r)^{\mathrm{red}}\sslash  \SL_r$$
of reducible characters of torus knots of type $(n,m)$. To be precise, in loc.\ cit.\, reducible representations are studied in terms of their semi-simplification, which is an element of a cartesian product of configuration spaces of orbits of the form
$$C_n(\Hom_{\kappa}(\Z_n\star\Z_m,\GL_r)^{\mathrm{irr}},\PGL_r),$$
where $\Hom_{\kappa}(\Z_n\star\Z_m,\GL_r)^{\mathrm{irr}}$ denotes the variety of irreducible representations with fixed eigenvalues determined by $\kappa$.

As it is common with configuration spaces, we would also like to consider the action of the group $S_n$  on the configuration space of fibers, $C_n(X,B)$, by permutation of the $n$-tuple of points. In particular, in this paper, we are interested in the limiting behavior of the action of the symmetric groups on the sequence of configuration spaces of fibers $\{C_n(X,B)\}_n$, which is a widely studied topic in the field of configuration spaces. For example, in \cite{church2012homological}, Church proves \emph{homological stability} of the sequence $\{C_n(X)/S_n\}_n$ for every manifold $X$ by proving that the sequence $\{C_n(X)\}$ satisfies what he calls \emph{representation stability}. In a similar way, Vakil and Woods introduce in \cite{vakil2015discriminants} a motivic analogue of homological stability called \emph{motivic stability}, and apply it to configuration spaces, showing that the sequence $\{C_n(X)/S_n\}_n$ satisfies this notion of stability as long as the sequence $\{\mathrm{Sym}^n X\}_n$ does.

Inspired by the concepts of representation and motivic stability, the notion \emph{motivic representation stability} is introduced in \cite{hablicsek2025motivic} by stating that a sequence of $S_n$-varieties $\{X_n\}_n$ is motivically representation stable if and only if all the sequences $\{X_n/S_{\lambda[n]}\}_n$ are motivically stable, where for a partition $\lambda=(\lambda_1,\ldots,\lambda_l)$ and an integer $n\geq |\lambda|+\lambda_1$, $\lambda[n]$ denotes the partition $(n-|\lambda|,\lambda_1,\ldots,\lambda_l)$ of $n$ and $S_{\lambda[n]}<S_n$ is the corresponding Young subgroup. In particular, motivic representation stability implies motivic stability of the sequence $\{X_n/S_n\}_n$, so it is particularly this stability. However, motivic representation stability is neither a stronger nor a weaker notion than representation stability. On one hand, by definition, it treats infinitely many representations and cohomology theories all at once. On the other hand, motivic representation stability does not automatically imply representation stability of each individual cohomological group $H^i(X_n;\Q)$.

To solve this problem, we introduce in Definition \ref{def:smrs} the notion of strong motivic representation stability (s.m.r.s. for short).

Regarding configuration spaces, motivic representation stability can be deduced from the works of Vakil and Woods \cite{vakil2015discriminants}, Howe \cite{howe2020motivic} and Bilu and Howe \cite{bilu2021motivic} as long as the sequence $\{\mathrm{Sym}^nX\}_n$ is motivically stable. Nevertheless, the results of loc.\ cit.\ do not imply strong motivic representation stability. This will be obtained as a corollary of our work.

The objective of this work is to prove that s.m.r.s. of the configuration space of fibers $C_n(X,B)$ is equivalent to s.m.r.s of the sequence $\{X^n\}_n$ as long as the map $f:X\to B$ satisfies a reasonable condition. To be precise, the main result of this paper is the following:

\begin{introthm}\label{thm:main} Assume that $\dim X_b<\dim X$ for each fiber $X\to B$. Then, the following are equivalent.
\begin{itemize}
    \item The sequence configuration spaces $\{C_n(X,B)\}_n$ satisfies s.m.r.s.
    \item The sequence $\{X^n\}_n$ satisfies s.m.r.s.
\end{itemize}
\end{introthm}

A particularly interesting consequence of Theorem \ref{thm:main} is that, under the hypothesis, strong motivic representation stability of configuration spaces of fibers depends only on the variety $X$, and not on the morphism $f:X\to B$.

% In this paper, our geometric hypothesis on the set-up is that each fiber $X_b$ is of smaller dimension than $\dim X$,
% \[\dim X_b< \dim X.\]
Note that over an algebraically closed field, the condition that $\dim X_b<\dim X$ for all $b\in B$ is equivalent to saying that for every irreducible component $C$ of $X$ of maximal dimension, the restriction $f|_C$ is not constant. 
% Indeed, if $f|_C$ is constant then 
% $$\dim X_{f(C)}=\dim C=\dim X.$$
% On the other hand, if $\dim X_b=\dim X$, then $f^{-1}(b)$ must contain an open subvariety of a component of maximal dimension. In other words, it must be constant in a Zariski open set of an irreducible component $C$ of maximal dimension, and by continuity of $f$, it must be constant on the whole $C$. 

% In this case, the dimension of the configuration spaces of fibers are of maximal dimension, namely $\dim C_n(X,B)=nd$.

Theorem \ref{thm:main} can be thought as the motivic version of \cite{petersen2017spectral} where it is shown that the compactly supported cohomology groups of configuration spaces satisfy ordinary representation stability.

In the case, when the virtual class of the variety $X$ is a monic polynomial in the Lefschetz motive, the sequence $\{X^n\}_n$ satisfies s.m.r.s (see Corollary \ref{cor:monicsmrs}). Therefore, we have the following statement.

\begin{introthm}\label{thm:B}
    Let $X$ be an algebraic variety whose virtual class is a monic polynomial in the Lefschetz motive. Let $f:X\to B$ be a morphism and assume that $\dim X_b<\dim X$ for each fiber $X\to B$. Then, the sequence of configuration spaces of fibers $\{C_n(X,B)\}_n$ is s.m.r.s.
\end{introthm}

We emphasize that while the virtual class of $X$ is a monic polynomial in the Lefschetz motive, the virtual class of configuration spaces of fibers $C_n(X,B)$ may not be generated by the Lefschetz motive (see Example \ref{ex:notlefschetz}). 

Going back to our original motivation, we apply Theorem \ref{thm:B} to the case of the configuration spaces of orbits. 

\begin{introthm}\label{thm:C}
    Let $G$ be a connected complex reductive group and consider the action of itself via conjugation. Then, the configuration spaces of orbits $\{C_n(G, G\sslash G)\}_n$ satisfy s.m.r.s.
\end{introthm}

For instance, Theorem \ref{thm:C} implies that the sequence of varieties
\[\{(A_1,..., A_n)\in \SL_2(\C)^n: \tr(A_i)\ne \tr(A_j)\mbox{ for }i\ne j\}_n\]
satisfies strong motivic representation stability.

% \Marci{TODO: finish this}
% and taking into account the results of [Cite], Theorem \ref{thm:main} opens the door to study motivic stability of character varieties of torus knots by relating it to the one of the configuration space of orbits. In this sense, 

% \Alex{cite papers where stability of character vars. is studied}

The paper is organized as follows. In Section 2, we collect some results on the representation theory of symmetric groups. In Section 3, we discuss the notion of motivic decomposition. In Section 4, we introduce the notion of strong motivic representation stability, and prove Corollary \ref{cor:monicsmrs}. In Section 5, we prove our main results, Theorems \ref{thm:main} and \ref{thm:B}. In Section 6, we discuss the relation of the strong motivic representation stability with the representation stability of E-polynomials. In Section 7, we discuss applications: on the configuration spae of orbits (Theorem \ref{thm:C}), on varieties of independent vectors, and on polynomial configuration spaces.

\textbf{Acknowledgments:} A.C. would like to thank Prof. Carlos Florentino for introducing him the problem of homological stability of configuration spaces in which this work is inspired. The author did part of this work at the Geometry Center of Utrecht University, so he would like to thank this institution and Prof. Álvaro del Pino for their hospitality. The author is partially supported by project CEX2023-001347-S, funded by MICIU/AEI/10.13039/501100011033 and by project PID2024-156578NB-I00, funded by MICIU/AEI/10.13039/501100011033 and by the European Regional Development Fund (ERDF, EU).

M.H was supported by the MTA Distinguished Guest Scientist Fellowship Programme 2026 and part of the work was done at the Budapest University of Technology and Economics.

\section{Preliminaries on the representation theory of symmetric groups}
We begin by studying the stability of both the internal and external products of irreducible representations of symmetric groups. To this end, given an integer partition $\lambda=(\lambda_1,\ldots,\lambda_l)$ and an integer $n\geq|\lambda|+\lambda_1$, we consider  the partition of $n$ given by $\lambda[n]=(n-|\lambda|,\lambda_1,\ldots,\lambda_l)$. We want to study the behavior with respect to tensor products of the irreducible representations of the symmetric group $S_n$ associated to partitions of the form $\lambda[n]$  when $n$ tends to infinity. We have two cases: the internal and the external tensor product.

\subsection{Stability of the internal product of representations of symmetric groups}
Let $n\in \N$ be a natural number, and let $\lambda[n], \mu[n]$ and $\eta[n]$ be partitions of $n$. Denote
$$g_{\lambda[n]\mu[n]}^{\eta[n]}:=\langle V_{\lambda[n]}\otimes V_{\mu[n]},V_{\eta[n]}\rangle,$$
so that 
$$V_{\lambda[n]}\otimes V_{\mu[n]}=\sum_{\eta[n]}g_{\lambda[n]\mu[n]}^{\eta[n]}V_{\eta[n]}\in R_{\Q}(S_n).$$
We recall two properties of these numbers due to Murnaghan that will be useful later in this work:

\begin{prop}\label{prop:murnaghan}
    Let $n\in \N$ be a natural number, and let $\lambda[n], \mu[n]$ and $\eta[n]$ be partitions of $n$. The following properties hold:
    \begin{itemize}
        \item[(i)] for $n\gg 0$ the numbers $g_{\lambda[n]\mu[n]}^{\eta[n]}$ are independent of $n$;
        \item[(ii)] for $\lambda$ and $\mu$ fixed, there is only a finite number of partitions $\eta$ such that $g_{\lambda[n]\mu[n]}^{\eta[n]}\neq0$ for some natural number $n\in\N$.
    \end{itemize}
\end{prop}

\begin{proof}
    See \cite{murnaghan1938}.
\end{proof}

\subsection{Stability of the internal product of representations of symmetric groups}
Let $m,n\in\N$ be two natural numbers, and let $\lambda[m],\mu[n]$ and $\eta[m+n]$ be partitions of $m,n$ and $m+n$ respectively. Consider the \emph{Littlewood-Richardson numbers} 
$c_{\lambda[m]\mu[n]}^{\eta[m+n]}:=\langle\Ind_{S_m\times S_n}^{S_{m+n}}(V_{\lambda[m]}\boxtimes V_{\mu[n]}),V_{\eta[m+n]}\rangle,$
so that 
$$\Ind_{S_m\times S_n}^{S_{m+n}}(V_{\lambda[m]}\boxtimes V_{\mu[n]})=\sum_{\eta[m+n]}c_{\lambda[m]\mu[n]}^{\eta[m+n]}V_{\eta[m+n]}\in R_{\Q}(S_{m+n}).$$
\begin{rmk}\label{rmk:def of LRnumbers}
    Our definition of the Littlewood-Richardson numbers differs from the classical one, as they are usually defined in terms of the Schur functions. To be precise, these numbers are classically defined as the coefficients appearing in the decomposition
    $$s_{\lambda[m]}s_{\mu[n]}=\sum_{\eta}c_{\lambda[m]\mu[n]}^{\eta[m+n]}s_{\eta[m+n]},$$
    where for a partition $\pi$, $s_\pi$ denotes the Schur funcion associated to $\pi$. Nevertheless, it is a classical result (see for example \cite[Section 9]{macdonald1998symmetric}) that both definitions are equivalent.
\end{rmk}

It is known (see \cite{fulton1997young}) that $c_{\lambda[m]\mu[n]}^{\eta[m+n]}$ is the number of possible fillings of the skew tableau of shape $\eta[m+n]/\lambda[m]$ with \emph{content $\mu[n]$}, i.e.\ with $n-|\mu|$ ones, $\mu_1$ twos, $\mu_2$ threes and so on, so that the rows are increasing and the columns are strictly increasing. Recall that the skew tableau of shape $\eta[m+n]/\lambda[m]$ is obtained from the Young tableau of shape $\lambda[m]$ by removing the Young tableau of shape $\eta[m+n]$. It is also known that the numbers $c_{\lambda[m]\mu[n]}^{\eta[m+n]}$ are symmetric in $\lambda[m]$ and $\mu[n]$. From these two properties one gets that
\begin{equation}\label{eq:LittRich=0}
    c_{\lambda[m]\mu[n]}^{\eta[m+n]}=0
\end{equation}
whenever $\lambda[m]>\eta[m+n]$ or $\mu[m]>\eta[m+n]$ in the lexicographical order.

\begin{prop}\label{prop:LittRich Stab}
    For $m$ fixed, the Littlewood-Richardson numbers $c_{\lambda[m]\mu[n]}^{\eta[m+n]}$ are independent of $n$ for $n\gg0$.
\end{prop}

\begin{proof}
    Let $A_{\lambda[m]\mu[n]}^{\eta[m+n]}$ be the set of all the possible fillings of the tableau of shape $\eta[m+n]/\lambda[m]$ with content $\mu[n]$. Let $n'\geq n$. We can find a map $f:A_{\lambda[m]\mu[n]}^{\eta[m+n]}\to A_{\lambda[m]\mu[n']}^{\eta[m+n']}$ in the following way: given a filling of the tableau of shape $\eta[m+n]/\lambda[m]$ with content $\mu[n]$, we can obtain a filling of the tableau of shape $\eta[m+n']/\lambda[m]$ with content $\mu[n']$ by adding $n'-n$ boxes to the first row, each one filled with a $1$.

    We are now going to prove that the map $f$ is a bijection for $n'\geq n\gg0$. Indeed, we would like to construct an inverse $f^{-1}:A_{\lambda[m]\mu[n']}^{\eta[m+n']}\to A_{\lambda[m]\mu[n]}^{\eta[m+n]}$ by removing $n'-n$ boxes filled with a $1$ in the first row of a tableau of shape $\eta[m+n']/\lambda[m]$ to obtain a filling of the tableau of shape $\eta[m+n]/\lambda[m]$. Nevertheless, this map is not well defined in general, since we can have two problems: the first problem is that there might not be $n'-n$ ones in the first row of the filling of the tableau of shape $\eta[m+n']/\lambda[m]$, and the second problem is that, even if there are enough ones in the first row, it might happen that removing the corresponding rows give rise to a tableau in which the columns are not strictly increasing.

    We observe that if $|\mu|<m+n-|\eta|-(m-|\lambda|)=n+|\lambda|-|\eta|$, then the first box of the first row of the tableau of shape $\eta[m+n]/\lambda[m]$ must contain a $1$, so the first $n'-n+1$ first boxes of the first row of the tableau of shape $\eta[m+n']/\lambda[m]$ must also contain ones independently of $n'$. This, solves the first problem. For the second problem, observe that if $|\mu|<m+n-|\eta|-\eta_1$, then, if we fill the first row of the tableau of shape $\eta[m+n]/\lambda[m]$ in an increasing order, then the boxes filled with a number greater than $1$ will have no boxes below them. If from a filling of the tableau of shape $\eta[m+n']/\lambda[m]$ we remove the $n'-n$ first boxes, the resulting first row will still be ordered increasingly. Thus, the boxes filled with a number greater than $1$ will have no boxes below them, and the columns of the tableau will still be filled in an strictly increasing order.

    We conclude that if $n>\max\{|\mu|-|\lambda|+|\eta|,|\mu|-m-n+\eta_1\}$, then the inverse $f^{-1}$ is well defined, so the sets $A_{\lambda[m]\mu[n]}^{\eta[m+n]}$ and $A_{\lambda[m]\mu[n']}^{\eta[m+n']}$ have the same number of elements.
\end{proof}

\section{Motivic decomposition}
Let $k$ be a field.

\begin{defi}
    The Grothendieck ring of varieties, $\KVar$, is defined as the free Abelian group generated by isomorphism classes of varieties over $k$ modulo the scissor relations of the form $[X]=[U]+[Z]$ where $Z$ is a  closed subvariety of $X$ and $U$ is the open complement of $Z$. 
\end{defi}
Note that indeed it is a ring where the product is given by $[X]\cdot [Y]=[X\times Y]$. For a variety $X$, we call its class $[X]\in \KVar$ the virtual class of $X$.

We consider the localized Grothendieck ring $\mathcal{M}_q:=\KVar[q^{-1}]$ where $q$ denotes the \emph{Lefschetz motive}, i.e.\ the class of the affine line $\aA^1$, sometimes also denoted by $\LL$. The powers of the virtual class of the affine line, $q$, induces a natural increasing filtration:
\[0\subseteq \dots\subseteq F_n\mathcal{M}_q\subseteq F_{n+1}\mathcal{M}_q\subseteq\dots \subseteq \mathcal{M}_q\]
where $F_n\mathcal{M}_q$ is the subgroup generated by the elements of the form $\frac{[X]}{q^s}$ where $X$ is an irreducible variety of dimension at most $s+n$. We denote the completion of $\mathcal{M}_q$ with respect to this filtration by $\widehat{\mathcal{M}_q}$.

Similarly, for a fixed finite group $G$, one can define the Grothendieck ring of $G$-varieties, $\mathrm{K}_0(G-\mathbf{Var}_k)$, as the free Abelian group generated by isomorphism classes of $G$-varieties modulo the scissor relation given by $G$-invariant closed subvarieties.

\subsection{Restriction and induction}
Given a subgroup $H\leq G$ of a finite group $G$, one can define restriction $\Res_H^G$ on $G$-varieties by simply restricting the $G$-action to the corresponding $H$-action. This induces a map of rings
\[\Res_H^G: \mathrm{K}_0(G-\mathbf{Var}_k)\to \mathrm{K}_0(H-\mathbf{Var}_k).\]
Similarly, to an $H$-variety $X$, the induction associates the $G$-variety $(G\times X)/H$ where $H$ acts diagonally (explicitly, $h.(g,x)=(gh^{-1}, hx)$) and the $G$-action is given by the $G$-action on the first component. The induction induces a map of Abelian groups (see \cite[Proposition 2.4]{hablicsek2025motivic})
\[\Ind_H^G:\mathrm{K}_0(H-\mathbf{Var}_k)\to \mathrm{K}_0(G-\mathbf{Var}_k).\]

Given a chain of subgroups $K\leq H\leq G$, we have the following.

\begin{lema}\label{lem:chainresind}
    Let $K\leq H\leq G$ be subgroups of a finite group $G$. Then, the maps of rings
    \[\Res_K^H\circ \Res_H^G \mbox{ and }\Res_K^G:\mathrm{K}_0(G-\mathbf{Var}_k)\to \mathrm{K}_0(K-\mathbf{Var}_k)\]
    are equal. Similarly, the maps of Abelian groups
     \[\Ind_H^G\circ \Ind_K^H \mbox{ and }\Ind_K^G:\mathrm{K}_0(K-\mathbf{Var}_k)\to \mathrm{K}_0(G-\mathbf{Var}_k)\]
     are equal.
\end{lema}

\begin{proof}
    It is enough to check the statement on the level of varieties. The first statement is immediate. For the second, we show that if $X$ is a $K$-variety, then there is a natural isomorphism between
    \[\Ind_H^G\circ\Ind_K^H(X) \mbox{ and }\Ind_K^G(X).\]
    Note that
    \[\Ind_H^G\circ\Ind_K^H(X)=\frac{G\times ((H\times X)/K)}{H}.\]
    Since the actions of $H$ and $K$ commute, we have that
    \[\Ind_H^G\circ \Ind_K^H(X)=\frac{G\times H\times X}{H\times K}\]
    with action
    \[(h',k)\cdot(g, h, x)=(gh'^{-1}, h'hk^{-1}, kx).\]
    Now, consider the morphism
    \[\frac{G\times H\times X}{H\times K}\to (G\times X)/K\]
    given by
    \[(g,h,x)\mapsto (gh,x).\]
    Indeed, this is a morphism, since
    \[(gh'^{-1}, h'hk^{-1}, kx)\mapsto (ghk^{-1}, kx)=k\cdot(gh,x).\]
    The inverse of this morphism
    \[ (G\times X)/K\to \frac{G\times H\times X}{H\times K}\]
    is given by
    \[(g, x)\mapsto (g,1,x).\]
    Indeed, $k\cdot(g,x)=(gk^{-1}, kx)\mapsto (gk^{-1}, 1, kx)=(k,k)\cdot(g, 1, x)$. This proves our statement.
\end{proof}

% In \cite{hablicsek2025motivic, vogel2024motivicphd}, following the definition of motivic stability of \cite{vakil2015discriminants}, motivic representation stability has been introduced.

\subsection{Motivic decomposition}
 In \cite{hablicsek2025motivic, vogel2024motivicphd}, the notion of motivic decomposition was introduced. The motivic decomposition decomposes a virtual class of a $G$-variety (a variety equipped with a finite group action of $G$) via the rational representations of $G$. We denote the rational representation ring of $G$ by $R_\Q(G)$. Note that we have restriction and induction maps on the level of the representations as well providing a ring map
 \[\Res_H^G: R_\Q(G)\to R_\Q(H)\]
 and an Abelian group map
 \[\Ind_H^G:R_\Q(H)\to R_\Q(G).\]
 
 \begin{remark}\label{rem:tworesind}
      We abuse notation and note the restriction and induction the same way for the representations and for the varieties. In this paper, we will explicitly say which one we mean when restriction or induction is used.
 \end{remark}

 The motivic decomposition depends on a choice of a very good set of conjugacy classes of subgroups (see \cite[Definition 2.12]{hablicsek2025motivic}). We include the definition for the sake of completeness. 
 
 \begin{defi}\label{def:verygood}
    Let $G$ be a finite group with rational representation ring $R_\Q(G)$. Let $\mathcal{H}$ be a set of conjugacy classes of subgroups of $G$. We define the map 
 \[\Psi^G_{\mathcal{H}}: R_\Q(G)\to \bigoplus_{[H]\in \mathcal{H}}\Z\]
 as $[V]\mapsto \langle T_H, \Res_H^G(V)\rangle_{[H]\in \mathcal{H}}$ sending a representation $V$ to the multiplicity of the trivial representation $T_H$ in the restriction $\Res_H^G(V)$ of the representation $V$. We say that a set of conjugacy classes of subgroups $\mathcal{H}$ is \emph{very good} if the map $\Psi^G_{\mathcal{H}}$ is an isomorphism of Abelian groups.
\end{defi}

\begin{ex}\label{ex:S_nverygood}
     In the case of $S_n$, the choice of subgroups
\[S_\lambda=S_{\lambda_1}\times S_{\lambda_2}\times...\times S_{\lambda_l}\leq S_n\]
given by all partitions $(\lambda_1, ..., \lambda_l)$ of $n$ provides a very good set of subgroups. 
\end{ex}

Explicitly, the motivic decomposition (see \cite[Theorem 2.18]{hablicsek2025motivic} for more details) provides a unique map of Abelian groups
    \[{\mathrm{K}_0(G-\mathbf{Var}_k)}\to \KVar\otimes_\Z R_\Q(G)\]
    so that for any $G$-variety $X$, the image that we denote by $[X]^{G}$ satisfies 
    \[\langle T_{H}, \Res_{H}^{G}[X]^{G}\rangle=[X/H]\]
    in $\KVar$ for every $H$ in the very good set of conjugacy classes of subgroups, $\mathcal{H}$ where $T_{H}$ denotes the trivial representation of the group $H$ and the restriction functor is defined for a group homomorphism $H\to G$ as
    \[\Res_H^G:\KVar\otimes_\Z R_\Q(G)\to \KVar\otimes_\Z R_\Q(H)\]\
    sending
\[[X]\otimes V\mapsto [X]\otimes \Res_H^G(V).\]

\begin{remark}
    Note that since the virtual classes involved in $[X]^G$ are given by linear combinations of classes of $[X/H]$, we have that the coefficient $[X]_\rho$ of the irreducible rational representation $\rho$ satisfies $[X]_\rho\in F_{\dim X}\mathcal{M}_q$.
\end{remark}

% We emphasize that the restriction map above acts on the group representations. There is another restriction map that can be defined that acts on the varieties. In fact, if $H\to G$ is a group homomorphism, one can regard a $G$-variety as an $H$-variety providing a group homomorphism
% \[\Res_H^G: \mathrm{K}_0(G-\mathbf{Var}_k)\to \mathrm{K}_0(H-\mathbf{Var}_k).\]
% By abuse of notation, we denote the two kinds of restriction maps the same way.

% Similarly, one can define two induction functors. First, given a subgroup $H\leq G$ we can act on the group representations
% \[\Ind_H^G:\KVar\otimes_\Z R_\Q(H)\to \KVar\otimes_\Z R_\Q(G)\]
% sending
% \[[X]\otimes V\mapsto [X]\otimes \Ind_H^G(V).\]
% Second, we can define induction as the functor that maps an $H$-variety $X$ to the $G$-variety $(G\times X)/H$ providing a group homomorphism
% \[\Ind_H^G:\mathrm{K}_0(H-\mathbf{Var}_k)\to \mathrm{K}_0(G-\mathbf{Var}_k).\]
% Again, we abuse notation, and denote the two induction maps the same way.

In general, motivic decomposition is not compatible with the different kinds of restriction or induction maps (see Remark \ref{rem:tworesind}). However, we have the following statements, generalizations of Lemmas 3.2 and 3.3 of \cite{DEAMORIN2025166}.

\begin{lema}\label{lem:restrictionnmotdecom}
    Let $H\leq G$ be finite groups and let $\mathcal{H}_H$ and $\mathcal{H}_G$ be very good set of conjugacy classes. Assume that for every $K\in \mathcal{H}_H$, we have that $K\in \mathcal{H}_G$. Then, for any $G$-variety $X$, we have that
    \[(\Res_H^G[X])^H=\Res^G_H [X]^G.\]
    (Here on the left side we use restriction on the variety first, then use motivic decomposition, on the right side we decompose first, then restrict the representations.)
\end{lema}

\begin{proof}
    By definition, for $K\in \mathcal{H}_H$, we have
    \[\langle T_K, \Res_K^H\Res_H^G[X]^G\rangle=\langle T_K, \Res_K^G[X]^G\rangle=[X/K]\]
    and
    \[\langle T_K, \Res_K^H(\Res_H^G[X])^H\rangle=[\Res_H^G[X]/K]=[X/K].\]
    By the uniqueness of the motivic decomposition, we are done.
\end{proof}

\begin{lema}\label{lem:inductionmotdecom}
    Let $H\leq G$ be finite groups and let $\mathcal{H}_H$ and $\mathcal{H}_G$ be very good set of conjugacy classes. Assume that for every $K\in \mathcal{H}_G$ and $g\in G$, $H\cap gKg^{-1}$ is $H$-conjugate to a subgroup in $\mathcal{H}_H$. Then, for any $H$-variety $X$, we have that
    \[(\Ind_H^G[X])^G=\Ind^G_H [X]^H.\]
    (Here on the left side we induce the variety first, then decompose motivically, on the right side we decompose first, then induce the representations.)
\end{lema}

\begin{proof}
    Let $K\in \mathcal{H}_G$. We would like to understand $\Ind_H^G(X)/K$. By definition $\Ind_H^G(X)=[(X\times G)/H]$. The map $X\to \pt$ induces the quotient map $\pi: (X\times G)/H\to G/H$. We stratify $G/H$ as $KgH/H$. The subgroup $K_g=K\cap gHg^{-1}$ acts on the inverse image $\pi^{-1}(KgH/H)$. Indeed, denoting the points of $(X\times G)/H$ as $[x,g]$ with the convention that
    \[[hx,g]=[x,gh]\]
    for $h\in H$ and with the $G$-action given by $g'.[x,g]=[x,g'g]$, we have 
    \[k.[x,g]=[x,kg]=[(g^{-1}kg)x,g).\]
    Using this identification, we obtain that $\pi^{-1}(KgH/H)=(X\times K)/K_g$ with $k\in K_g$ acting on $X$ by $g^{-1}kg$.  Therefore, we obtain that 
    \[\Ind_H^G(X)/K=\sqcup_{g\in K\backslash G/H} X/L_g\]
    where $L_g=g^{-1}K_gg$.

    Similar calculation can be done on the representation theory side, showing that
    \[\langle T_K, (\Ind_H^G[X])^G\rangle= \sum_{g\in K\backslash G/H} [X/L_g]=\langle T_K, \Ind^G_H [X]^H\rangle\]
    implying our statement.
\end{proof}

\begin{ex}
    Let $m\leq n$, and consider the very good sets, $\mathcal{H}_{S_m}$ and $\mathcal{H}_{S_n}$, of conjugacy classes of subgroups of $S_m$ and $S_n$ respectively given by partitions of $m$ and $n$ as in Example \ref{ex:S_nverygood}. Then, $\mathcal{H}_{S_m}$ and $\mathcal{H}_{S_n}$ satisfy the assumptions of Lemmas \ref{lem:restrictionnmotdecom} and \ref{lem:inductionmotdecom}.
\end{ex}

\subsection{K\"unneth-formula}
One of the interesting features of the motivic decomposition is that K\"unneth-formula does not hold in general. However, we have the following lemma that will be used in the paper.

\begin{lema}\label{lem:motdecomproduct}
    Let $G_1$ and $G_2$ be groups with very good set of conjugacy classes of subgroups $\mathcal{H}_1$ and $\mathcal{H}_2$. Assume that $\mathcal{H}_1\times \mathcal{H}_2$ provides a very good set of conjugacy classes of subgroups of $G_1\times G_2$. Then,
    \[[X\times Y]^{G_1\times G_2}=[X]^{G_1}\boxtimes [Y]^{G_2}\]
    for any $G_1$-variety $X$ and $G_2$-variety $Y$.
\end{lema}

\begin{proof}
    Let $K\times L\in \mathcal{H}_1\times \mathcal{H}_2$. Then,
    \[ [X\times Y/K\times L]=[X/K]\times [Y/L].\]
    Furthermore,
    \[\langle T_{K\times L}, \Res_{K\times L}^{G_1\times G_2}[X\times Y]^{G_1\times G_2}\rangle =\langle T_{K\times L}, \Res_K^{G_1}[X]^{G_1}\boxtimes \Res_L^{G_2}[Y]^{G_2}\rangle =\]
    \[=[X/K]\times [Y/L].\]
    By the uniqueness of the motivic decomposition, we are done.
\end{proof}

\begin{ex}
    The groups $G_1=S_n$ and $G_2=S_m$ satisfy the assumption of Lemma \ref{lem:motdecomproduct} for the very good set of conjugacy classes of subgroups of Example \ref{ex:S_nverygood}.

    Similarly, given two partitions $\lambda$ and $\rho$, the groups $G_1=S_\lambda$ and $G_2=S_\rho$ also satsify the assumptions of Lemmas \ref{lem:restrictionnmotdecom}, \ref{lem:inductionmotdecom} and \ref{lem:motdecomproduct} where the very good sets of conjugacy classes of subgroups are given by small Young subgroups.
\end{ex}

% \Alex{also for Young subgroups}

\section{(Strong) motivic representation stability}
 In \cite{hablicsek2025motivic, vogel2024motivicphd}, following the definition of motivic stability of \cite{vakil2015discriminants}, motivic representation stability has been introduced.

We consider the motivic decomposition for $S_n$ with the very good set of conjugacy classes of subgroups given by the choice of subgroups
\[S_\lambda=S_{\lambda_1}\times S_{\lambda_2}\times...\times S_{\lambda_l}\leq S_n\]
given by partitions $(\lambda_1, ..., \lambda_l)$ of $n$. We denote the coefficient of the representation $V_\lambda$ inside $[X]^{S_n}$ by $[X]_{\lambda}$. 

\begin{defi}
    A sequence $\{X_n\}_{n\in\N}$ of $S_n$-varieties is \emph{motivically representation stable} if for all partitions $\lambda$, the sequence 
    \[\frac{[X_n/S_{\lambda[n]}]}{q^{\dim X_n}}\] converges in $\widehat{\mathcal{M}}_q$.
\end{defi}

\begin{remark}
    The notion of motivic representation stability is motivated by the notion of representation stability of \cite{church2012homological, church2013representation}.
\end{remark}

The following theorem (see \cite[Theorem 2.26]{hablicsek2025motivic} or \cite[Proposition 7.3.3]{vogel2024motivicphd}) shows that the notion of motivic representation stability is equivalent to the motivic stability of the coefficients of the representations $V_{\lambda[n]}$ in the sense of \cite{vakil2015discriminants}.

\begin{thm}
    Let $\{X_n\}_n$ be a sequence of varieties over $k$ equipped with an action of the symmetric groups $\{S_n\}_n$. Then, $\{X_n\}_n$ is motivically representation stable, if and only if, for any partition $\lambda$, in the motivic decomposition, the coefficient $[X_n]_{\lambda[n]}$ is motivically stable. In other words, the motivic decomposition is motivically stable.\qed
\end{thm}

While motivic representation stability is inspired by representation stability, motivic representation stability does not imply representation stability of motivic measures. To fix this, we introduce the notion of strong motivic representation stability.

\begin{defi}\label{def:smrs}
    Let $\{X_n\}_{n\in\N}$ be a sequence of $S_n$-varieties. We say that $\{X_n\}_n$ is \emph{strongly motivically representation stable} (s.m.r.s. for short) if it is motivically representation stable and for all $k<0$ there exists $M>0$ such that for any integer $n\in\Z$ and any partition $\lambda$ satisfying $n\geq |\lambda|+\lambda_1$ and $|\lambda|>M$ it holds 
    \[\frac{[X_n]_{\lambda[n]}}{q^{\dim X_n}}\in F_k\mathcal{M}_q.\] We will call this last property \emph{dominance of small partitions}.
\end{defi}

\begin{ex}\label{ex:afine}
    For the affine space $\aA^p$, the sequence $\{(\aA^p)^n\}_n$ with the action of $S_n$ by permutation is s.m.r.s. Indeed, the $S_n$-equivariant virtual class of $\aA^p$ is
    $$[(\aA^p)^n]^{S_n}=[\aA^{pn}]T_{S_n},$$
    where $T_{S_n}$ is the trivial representation of $S_n$, so, for any partition $\lambda$,
    $$\frac{[(\aA^p)^n/S_{\lambda[n]}]}{\q^{pn}}=1,$$
    and $[(\aA^p)^n]_{\mu[n]}=0$ for every partition $\mu\neq \varnothing$.
\end{ex}

\begin{ex}\label{ex:mrsnotsmsrs}
    Consider the sequence $X_n=S_n/A_n$. In other words, each $X_n$ is isomorphic to the union of two points, moreover, the $S_n$-action is given by the natural $S_n$-action on $S_n/A_n$. The motivic decomposition yields $[X_n]^{S_n}=1\cdot T+1\cdot \mbox{sgn}$ where $T$ is the trivial representation and $\mbox{sgn}$ is the sign representation. Thus, the sequence, $\{S_n/A_n\}_n$ is motivically representation stable, since each coefficient $[X_n]_{\lambda[n]}$ is eventually 0 except for $V_{[n]}$ (which is 1). However, since the sign representation's coefficient satisfies  $1\not \in F_{-1}\mathcal{M}_q$, thus, the sequence $\{S_n/A_n\}_n$ is not s.m.r.s. 
\end{ex}

The following lemma is immediate from the definition.

\begin{lema}\label{lma:filtration additive}
    For each integer $k\in \Z$, the step $F_k\mathcal{M}_q$ of the filtration is closed under sums.\qed
\end{lema}

The following statement shows that the s.m.r.s property is respected with respect to an extra factor.

\begin{prop}\label{prop:stability of Ind}
    Let $m\in \N$ and let $Y$ be a $S_m$-variety. Let $\{Z_n\}_n$ be a sequence of $S_n$-varieties, that is s.m.r.s. Then, the sequence $\{\Ind_{S_m\times S_n}^{S_{m+n}}(Y\times Z_n)\}_n$ is s.m.r.s.
\end{prop}

\begin{proof}
    Let $[Y]^{S_m}=\sum_{\lambda[m]}[Y]_{\lambda[m]}V_{\lambda[m]}$ and $[Z_n]^{S_n}=\sum_{\mu[n]}[Z_n]_{\mu[n]}V_{\mu[n]}$, so that 
    $$\begin{aligned}
            [\Ind_{S_m\times S_n}^{S_{m+n}}(Y\times Z_n)]^{S_{m+n}}=&\Ind_{S_m\times S_n}^{S_{m+n}}[Y\times Z_n]^{S_m\times S_n}\\
            =&\Ind_{S_m\times S_n}^{S_{m+n}}([Y]^{S_m}\boxtimes[Z]^{S_n})\\
            =&\sum_{\eta[n+m]}\sum_{\lambda[m],\mu[n]}[Y]_{\lambda[m]}[Z_n]_{\mu[n]}c_{\lambda[m]\mu[n]}^{\eta[m+n]}V_{\eta[m+n]},
    \end{aligned}$$
    where $c_{\lambda[m]\mu[n]}^{\eta[m+n]}V_{\eta[m+n]}$ are the Littlewood-Richardson numbers. Here the first equality comes from Lemma \ref{lem:inductionmotdecom}, and the second equality comes from Lemma \ref{lem:motdecomproduct}.
    
    Denote
    $$a_{\eta[m+n]}=\sum_{\lambda[m],\mu[n]}[Y]_{\lambda[m]}[Z_n]_{\mu[n]}c_{\lambda[m]\mu[n]}^{\eta[m+n]}.$$
    To prove that $\{\Ind_{S_m\times S_n}^{S_{m+n}}Y\times Z_n\}_n$ is s.m.r.s.\ we have to prove that, for each $k<0$, the two following conditions hold:
    \begin{itemize}
        \item there exists $M>0$ such that if $m+n\geq |\eta|>M$, then 
        \[\frac{a_{\eta[m+n]}}{q^{\dim Y+\dim Z_n}}\in F_k\mathcal{M}_q\] (dominance of small partitions); and
        \item for each partition $\eta$, there exists $N_{\eta}>0$ such that for $n_1,n_2>N_{\eta}$ we have
        \[\frac{a_{\eta[m+n_1]}}{q^{\dim Y+\dim Z_{n_1}}}-\frac{a_{\eta[m+n_2]}}{q^{\dim Y+\dim Z_{n_2}}}\in F_k\mathcal{M}_q\]
        ($\{a_{\eta[m+n]}/q^{\dim Y+\dim Z_n}\}_n$ is a Cauchy sequence).
    \end{itemize}
    Since $\{Z_n\}_n$ is s.m.r.s.\ there exists $M_0$ such that if $n\geq |\mu|>M_0$, then $[Z_n]_{\mu[n]}/q^{\dim Z_n}\in F_k\mathcal{M}_q$. Let us write 
    $$a_{\eta[m+n]}^{>}:=\sum_{\lambda[m],\mu[n],|\mu|>M_0}[Y]_{\lambda[m]}[Z_n]_{\mu[n]}c_{\lambda[m]\mu[n]}^{\eta[m+n]}$$
    and
    $$a_{\eta[m+n]}^{\leq}:=\sum_{\lambda[m],\mu[n],|\mu|\leq M_0}[Y]_{\lambda[m]}[Z_n]_{\mu[n]}c_{\lambda[m]\mu[n]}^{\eta[m+n]}$$
    so that $a_{\eta[m+n]}=a_{\eta[m+n]}^{>}+a_{\eta[m+n]}^{\leq}$. It always holds that $\dim[Y]_{\lambda[m]}\leq \dim Y$, so, for $|\mu|>M_0$, we have that for all partitions $\lambda$ and integers $m\in\Z$ and $n\geq |\mu|+\mu_1$, 
    $$\frac{[Y]_{\lambda[m]}[Z_n]_{\mu[n]}}{q^{\dim Y+\dim Z_n}}=\frac{[Y]_{\lambda[m]}}{q^{\dim Y}}\frac{[Z_n]_{\mu[n]}}{q^{\dim Z_n}}\in F_k\mathcal{M}_q.$$
    In particular, 
    \[\frac{a_{\eta[m+n]}^{>}}{q^{\dim Y+\dim Z_n}}\in F_k\mathcal{M}_q\]
    independently of $\eta,m$ and $n$. In view of this, we only need to prove the dominance of small partitions and the Cauchy property for $a_{\eta[m+n]}^\leq$.

    The dominance by small partitions is easy, since, by equation (\ref{eq:LittRich=0}), the Littlewood-Richardson numbers $c_{\lambda[m]\mu[n]}^{\eta[m+n]}$ are $0$ if $m+n-|\eta|<n-|\mu|$ or, equivalently, $|\eta|>|\mu|+m$, from where we deduce that, for $|\eta|>M:=M_0+m$, we have $a_{\eta[m+n]}^\leq=0\in F_k\mathcal{M}_q$.

    To prove that the sequence 
    \[\left\{\frac{a_{\eta[m+n]}^\leq}{q^{\dim Y+\dim Z_n}}\right\}_n\]
    is Cauchy, recall that by Proposition \ref{prop:LittRich Stab}, for fixed partitions $\lambda,\mu$ and $\eta$ and for fixed integer $m$, the Littlewood-Richardson numbers $c_{\lambda[m]\mu[n]}^{\eta[m+n]}$ are independent of $n$ for $n$ sufficiently big. Therefore, for fixed $\eta$, we can always find an integer $N_0>0$ such that if $n>N$, then $c_{\lambda[m]\mu[n]}^{\eta[m+n]}$ is independent of $n$ for all partitions $\lambda$ and $\mu$ with $|\mu|\leq M_0$. Now, for every $\mu$ with $|\mu|\leq M_0$ there exists $N_{\mu}$ such that $n_1,n_2>N_\mu$ implies that 
    $$\frac{[Z_{n_1}]_{\mu[n_1]}}{q^{\dim Z_{n_1}}}-\frac{[Z_{n_2}]_{\mu[n_2]}}{q^{\dim Z_{n_2}}}\in F_k\mathcal{M}_q.$$
    Taking $N_\eta:=\max\{N_0,N_\mu\ | \ |\mu|\leq M_0\}$ we have 
    \begin{align*}
        \frac{a_{\eta[m+n_1]}^\leq}{q^{\dim Y+\dim Z_{n_1}}}-\frac{a_{\eta[m+n_2]}^\leq}{q^{\dim Y+\dim Z_{n_2}}}=&\sum_{\lambda,|\mu|\leq M_0}\frac{[Y]_{\lambda[m]}[Z_{n_1}]_{\mu[n_1]}}{q^{\dim Y+\dim Z_{n_1}}}c_{\lambda[m]\mu[n_1]}^{\eta[m+n_1]}\\
        &-\sum_{\lambda,|\mu|\leq M_0}\frac{[Y]_{\lambda[m]}[Z_{n_2}]_{\mu[n_2]}}{q^{\dim Y+\dim Z_{n_2}}}c_{\lambda[m]\mu[n_2]}^{\eta[m+n]}\\
        =&\sum_{\lambda,|\mu|\leq M_0}\frac{[Y]_{\lambda[m]}}{q^{\dim Y}}\hat{c}_{\lambda[m]\mu}^{\eta}\left(\frac{[Z_{n_1}]_{\mu[n_1]}}{q^{\dim Z_{n_1}}}-\frac{[Z_{n_2}]_{\mu[n_2]}}{q^{\dim Z_{n_2}}}\right)\in F_k\mathcal{M}_q,
    \end{align*}
    where $\hat{c}_{\lambda[m]\mu}^{\eta}=c_{\lambda[m]\mu[n_1]}^{\eta[m+n_1]}=c_{\lambda[m]\mu[n_2]}^{\eta[m+n]}$ and, again, we have used that, since $\dim[Y]_{\lambda[m]}\leq \dim Y$, it holds $\frac{[Y]_{\lambda[m]}}{q^{\dim Y}}\cdot F_k\mathcal{M}_q\subseteq F_k\mathcal{M}_q$.
\end{proof}

The s.m.r.s property is also respected for products.

\begin{thm}\label{thm:prod is s.m.r.s.}
    Let $\{X_n\}_n$ and $\{Y_n\}_n$ be two sequences of $S_n$-varieties that are s.m.r.s. Then, if the Motivic K\"unneth theorem decomposition holds for $X_n$ and $Y_n$ for all $n$, i.e
    $$[X_n\times Y_n]^{S_n}=[X_n]^{S_n}\otimes [Y_n]^{S_n}$$
    holds for all $n\in \N$, then, the sequence $\{X_n\times Y_n\}_n$ (with the diagonal action) is s.m.r.s.
\end{thm}

\begin{proof}
    By hypothesis, we can write 
    $$[X_n\times Y_n]^{S_n}=[X_n]^{S_n}\otimes[Y_n]^{S_n}=\sum_{\eta[n]}\sum_{\lambda[n],\mu[n]}[X_n]_{\lambda[n]}[Y_n]_{\mu[n]}g_{\lambda[n],\mu[n]}^{\eta[n]}V_{\eta[n]}.$$
    Let us first prove that the sequences $a_{\eta[n]}/q^{\dim X_n+\dim Y_n}$ converge in $\widehat{\mathcal{M}}_q$, where
    $$a_{\eta[n]}:=[X_n\times Y_n]_{\eta[n]}=\sum_{\lambda[n],\mu[n]}[X_n]_{\lambda[n]}[Y_n]_{\mu[n]}g_{\lambda[n],\mu[n]}^{\eta[n]}.$$
    To do this, we need to see that $\{a_{\eta[n]}/q^{\dim X_n+\dim Y_n}\}_n$ is a Cauchy sequence. Let $k>0$ and let $M>0$ such that for all $n\in\N$ and all partitions $\lambda$ and $\mu$ with $n\geq |\lambda|+\lambda_1,|\mu|>M$, it holds 
    $$\frac{[X_n]_{\lambda[n]}}{q^{\dim X_n}},\frac{[Y_n]_{\mu[n]}}{q^{\dim Y_n}}\in F_k\mathcal{M}_q.$$
    For each partitions $\lambda$ and $\mu$ with $|\lambda|,|\mu|\leq M$, the sequences $\{[X_n]_{\lambda[n]}/q^{\dim X_n}\}_n$ and $\{[Y_n]_{\mu[n]}/q^{\dim Y_n}\}_n$ are convergent, so also the sequence
    $$\left\{\frac{[X_n]_{\lambda[n]}[Y_n]_{\mu[n]}}{q^{\dim X_n+\dim Y_n}}\right\}_n$$
    is convergent, and, hence, Cauchy. Since there is only a finite number of partitions $\lambda$ and $\mu$ satisfying $|\lambda|,|\mu|\leq M$, we can find an integer $N>M$ such that, if $n,m\geq N$, then
    $$\frac{[X_n]_{\lambda[n]}[Y_n]_{\mu[n]}}{q^{\dim X_n+\dim Y_n}}-\frac{[X_m]_{\lambda[m]}[Y_m]_{\mu[m]}}{q^{\dim X_m+\dim Y_m}}\in F_k\mathcal{M}_q.$$
    Moreover, since for $n,m\gg0$, the numbers $g_{\lambda[n]\mu[n]}^{\eta[n]}$ and $g_{\lambda[m]\mu[m]}^{\eta[m]}$ are independent of $n$ and $m$ by Proposition \ref{prop:murnaghan}(i), we can take $N$ big enough so that this condition is satisfied for every $\lambda$ and $\mu$ with $|\lambda|,|\mu|\leq M$.
    
    Let us take $n,m>N$. In these conditions, we can write 
    \begin{align*}
    \frac{a_{\eta[n]}}{q^{\dim X_n+\dim Y_n}}-\frac{a_{\eta[m]}}{q^{\dim X_m+\dim Y_m}}=&\sum_{|\lambda|>M\text{ or }|\mu|>M}\left(\frac{[X_n]_{\lambda[n]}[Y_n]_{\mu[n]}}{q^{\dim X_n+\dim Y_n}}g_{\lambda[n]\mu[n]}^{\eta[n]}-\right.\\
    &\qquad\left. \frac{[X_m]_{\lambda[m]}[Y_m]_{\mu[m]}}{q^{\dim X_m+\dim Y_m}}g_{\lambda[m]\mu[m]}^{\eta[m]}\right)\\
    &+\sum_{|\lambda|,|\mu|\leq M}\left(\frac{[X_n]_{\lambda[n]}[Y_n]_{\mu[n]}}{q^{\dim X_n+\dim Y_n}}-\frac{[X_m]_{\lambda[m]}[Y_m]_{\mu[m]}}{q^{\dim X_m+\dim Y_m}}\right)g_{\lambda[n]\mu[n]}^{\eta[n]}.
    \end{align*}
    By Lemma \ref{lma:filtration additive}, it is enough to see that each of the summands of the right hand side of this equation lie on $F_k\mathcal{M}_q$. But,
    the summands corresponding to partitions with $|\lambda|,|\mu|\leq M$ already lie in $F_k\mathcal{M}_q$ by definition of $N$. For the other summands, if either $|\lambda|>M$ or $|\mu|>M$, then both $\frac{[X_n]_{\lambda[n]}[Y_n]_{\mu[n]}}{q^{\dim X_n+\dim Y_n}}$ and $\frac{[X_m]_{\lambda[m]}[Y_m]_{\mu[m]}}{q^{\dim X_m+\dim Y_m}}$ lie on $F_k\mathcal{M}_q$. Indeed, let us do it for $n$ with $|\lambda|>M$, the other cases being analogous. We have
    \begin{align*}
        \dim ([X_n]_{\lambda[n]}[Y_n]_{\mu[n]})-(\dim X_n+\dim Y_n)=& \dim [X_n]_{\lambda[n]}+\dim[Y_n]_{\mu[n]}-\dim X_n-\dim Y_n\\
        <&k+\dim[Y_n]_{\mu[n]}-\dim Y_n\leq k,
    \end{align*}
    where the last inequality is because $\dim Y_n\geq \dim [Y_n]_{\mu[n]}$ for all partitions $\mu$.

    Let us now check the dominance by small partitions. As before, for each $k\in \Z$, let $M>0$ such that if $n-\lambda_1\geq|\lambda|,|\mu|>M$, then $[X_n]_{\lambda[n]}/q^{\dim X_n},[Y_n]_{\mu[n]}/q^{\dim Y_n}\in F_k\mathcal{M}_q$. For each $\lambda$ and $\eta$ with $|\lambda|,|\eta|\leq M$, by Proposition \ref{prop:murnaghan}(ii) there is only a finite number of partitions $\eta$ such that $g_{\lambda[n]\mu[n]}^{\eta[n]}\neq 0$. Therefore, we can find $N>M$ such that if $|\eta|>N$, then $g_{\lambda[n]\mu[n]}^{\eta[n]}=0$ for all $\lambda$ and $\mu$ with $|\lambda|,|\mu|\leq M$ and, hence, 
    $$a_{\eta[n]}=\sum_{|\lambda|\text{ or }|\mu|>M}[X_n]_{\lambda[n]}[Y_n]_{\mu[n]}g_{\lambda[n]\mu[n]}^{\eta[n]}.$$
    As before, each $[X_n]_{\lambda[n]}[Y_n]_{\mu[n]}/q^{\dim X_n+\dim Y_n}\in F_k\mathcal{M}_q$, so by Lemma \ref{lma:filtration additive}, we have that $a_{\eta[n]}/q^{\dim X_n+\dim Y_n}\in F_k\mathcal{M}_q$.
\end{proof}

\begin{remark}
    The Motivic K\"unneth decomposition does not hold in general (see \cite[Remark 2.30]{hablicsek2025motivic} for more details).
\end{remark}

\begin{remark}
    While Theorem \ref{thm:prod is s.m.r.s.} seems to be a straightforward statement, it does not hold for motivic representation stability, i.e., without the s.m.r.s assumption. In fact, consider a variant of Example \ref{ex:mrsnotsmsrs}:
    \[X_n=\begin{cases} \pt & n\mbox{ is odd}\\
    S_n/A_n & n\mbox{ is even}.
    \end{cases}
    \]
    Then, the motivic decomposition of $X_n$ is given by
    \[
    [X_n]^{S_n}=\begin{cases} 1\cdot T & n\mbox{ is odd}\\
    1\cdot T+1\cdot \mbox{sgn} & n\mbox{ is even}.
    \end{cases}
    \]
    We see that $\{X_n\}_n$ is a motivically representation stable sequence of $S_n$-varieties. Furthermore, $X_n\times X_n$ satisfies motivic K\"unneth-formula, providing
    \[[X_n\times X_n]^{S_n}=
    \begin{cases} 1\cdot T & n\mbox{ is odd}\\
    2\cdot T+2\cdot \mbox{sgn} & n\mbox{ is even}.
    \end{cases}
    \]
    In particular, $[X_n\times X_n/S_n]$ is not motivically stable.
\end{remark}

After the preliminary results, we move on to prove our main theorem of the section, Corollary \ref{coro:Xn is stable}. We start with the following lemma.

\begin{lema}\label{lma:max deg in trivial}
    Let $X$ be an $S_n$-variety such that all the virtual classes $[X/S_\mu]$ are monic polynomials in the Lefschetz motive. Then, the coefficients $[X]_\lambda\in \Kvar_\K$ of the $S_n$-equivariant virtual class of $X$ satisfy
    $$\dim[X]_{(n)}=\dim X>\dim [X]_\lambda$$
    for any partition $\lambda\neq (n)$.
\end{lema}

\begin{proof}
    Let $A=(K_{\lambda\mu})_{\mu, \lambda}$ be the matrix whose coefficients are the Kostka numbers and denote $A^{-1}=(K^{\lambda\mu})_{\lambda,\mu}$, and let $([X/S_\mu])_{\mu}$ be the vector whose entries are the virtual classes $[X/S_\mu]$. By \cite[Section 5]{calleja2024configuration}, the coefficients of the $S_n$-equivariant virtual class of $X$ are given by the equation
    $$([X]_\lambda)_\lambda=A^{-1}([X/S_\mu])_\mu,$$
    so 
    $$[X]_\lambda=\sum_\mu[X/S_\mu]K^{\lambda\mu},$$
    which is a polynomial on $q$ of degree $\dim [X]_\lambda$. Let us see that this degree is equal to $\dim X$ if $\lambda=(n)$ and it is strictly lower otherwise. Indeed, let $d=\dim X$. Since all the virtual classes $[X/S_\mu]$ are monic polynomials in $q$, we have that
    $$[X]_\lambda=\left(\sum_\mu K^{\lambda\mu}\right)q^d+h(q),$$
    where $h(q)$ is a polynomial of degree strictly lower than $d$. It is known that the Kostka numbers satisfy that $K_{(n)\mu}=1$ for all partitions $\mu$ of $n$. Hence, 
    $$\sum_\mu K^{\lambda\mu}=\sum_\mu K_{(n)\mu}K^{\lambda\mu}$$
    which is the coefficient of $AA^{-1}=I$ in the column corresponding to $(n)$ and the line corresponding to $\lambda$, so it must be $1$ if $\lambda=(n)$ and $0$ otherwise, and we conclude the result.
\end{proof}

\begin{coro}\label{coro:Xn and Cn low degree}
    Let $X$ be an algebraic variety whose virtual class is a monic polynomial in the Lefschetz motive. Then, for every $n\in \N$, we have that both $X^n$ and $C_n(X)$ satisfy
    $$\dim [X^n]_{(n)}=n\dim X>\dim[X^n]_\lambda$$
    and
    $$\dim[C_n(X)]_{(n)}=n\dim X>\dim[C_n(X)]_{\lambda}$$
    for all partitions $\lambda\neq (n)$.
\end{coro}

\begin{proof}
    By \cite{gusein2004power}, all the virtual classes of the quotients $[X^n/S_\mu]$ and $[C_n(X)/S_\mu]$ are monic polynomials on the Lefschetz motive, so the result follows from Lemma \ref{lma:max deg in trivial}.
\end{proof}

\begin{thm}\label{thm:union is s.m.r.s.}
    Let $X$ and $Y$ be two algebraic varieties with $\dim X>\dim Y$ whose virtual classes are polynomials in the Lefschetz motive, the one of $X$ being monic. Then, the sequence $\{(X\sqcup Y)^n\}_n$ with the action of $S_n$ by permutation is s.m.r.s.\ if and only if $\{X^n\}_n$ is s.m.r.s.
\end{thm}

\begin{proof}
    First of all, the sequences $\{X^n\}_n$ and $\{(X\sqcup Y)^n\}_n$ are motivically representation stable using Example 2.11 and Lemma 4.1 of \cite{hablicsek2025motivic}. 
    
    We now show the direction that if the sequence $\{X^n\}_n$ is s.m.r.s, then so is $\{(X\sqcup Y)^n\}_n$. Since both sequences are motivically representation stable, therefore, we only need to show the dominance of small partitions property.

    Note that there is an isomorphism of $S_n$-varieties
    $$(X\sqcup Y)^n\cong \bigsqcup_{i=0}^n\Ind_{S_{n-i}\times S_{i}}^{S_n}(X^{n-i}\times Y^{i}).$$
    Thus, the $S_n$-equivariant virtual class of $(X\sqcup Y)^n$ is 
    \begin{align*}
        [(X\sqcup Y)^n]^{S_n}&=\sum_{i=0}^n[\Ind_{S_{n-i}\times S_{i}}^{S_n}(X^{n-i}\times Y^{i})]^{S_n}=\\
        &=\sum_{i=0}^n\Ind_{S_{n-i}\times S_{i}}^{S_n}[X^{n-i}\times Y^{i}]^{S_{n-i}\times S_{i}}.
    \end{align*}
   Here the second equality comes from Lemma \ref{lem:inductionmotdecom}. 

    Note that $\dim(X\sqcup Y)=\dim X>\dim Y$, therefore:
    \[\frac{[(X\sqcup Y)^n]^{S_n}}{q^{n\dim X}}=\sum_{i=0}^n\frac{1}{q^{i(\dim X-\dim Y)}}\frac{\Ind_{S_{n-i}\times S_{i}}^{S_n}[X^{n-i}\times Y^{i}]^{S_{n-i}\times S_{i}}}{q^{(n-i)\dim X}\cdot q^{\dim Y}}\]
    in $\mathcal{M}_q$. Since, induction does not change the dimension of a variety, therefore, given a positive integer $r>0$, we have that
    \[\frac{[(X\sqcup Y)^n]^{S_n}}{q^{n\dim X}}\equiv \frac{1}{q^{n\dim X}} \sum_{i=0}^r\Ind_{S_{n-i}\times S_{i}}^{S_n}[X^{n-i}\times Y^{i}]^{S_{n-i}\times S_{i}}\]
    in $F_{-r}\mathcal{M}_q$.
    
    For every $r$ this is a finite sum, and for every fixed $i$, the sequence $\{X^{n-i}\}_n$ is s.m.r.s, thus by using Proposition \ref{prop:stability of Ind}, we get that the sequence obeys the dominance of small partitions. This proves one direction of the statement.

    For the other direction, we use the same idea. Note that
    \[[X^n]^{S_n}=[(X\sqcup Y)^n]^{S_n}-\sum_{i=1}^n[\Ind_{S_{n-i}\times S_{i}}^{S_n}(X^{n-i}\times Y^{i})]^{S_n}.\]
    % \Alex{I think that this equality is enough to prove the equivalence. If you do your trick of quotienting by $F_{-r}M_q$ you get that the difference between $[X^n]/q^{n\dim X}$ and $[(X\sqcup Y)^n]/q^{n\dim X}$ is something s.m.r.s., so one is s.m.r.s. iff the other one is}
    Applying this idea over and over again, we obtain that $[X^n]^{S_n}$ can be written as a finite sum of iterated inductions
    \[[X^n]^{S_n}=\sum_{s\geq 0}(-1)^s\sum_{\substack{i_1,...,i_s\geq 1\\ i_1+...+i_s\leq n}}...\Ind_{S_{n-m+i_s}\times S_{i_{s-1}}}^{S_{n-m+i_s+i_{s-1}}}(\Ind_{S_{n-m}\times S_{i_s}}^{S_{n-m+i_s}}((X\sqcup Y)^{n-m}\times Y^{i_s})\times Y^{i_{s-1}})...\]
    where $m=i_1+...+i_s$. We use the same trick as above: we fix $r>0$. Then, in $F_{-r}\mathcal{M}_q$, we have that
    \[\frac{[X^n]^{S_n}}{q^{n\dim X}}\]
    is equal to a finite sum of iterated inductions. We can use Proposition \ref{prop:stability of Ind} to finish the proof.   
\end{proof}

Now, we are ready to show our main theorem of this section.

\begin{coro}\label{coro:Xn is stable}
    Let $X$ be a variety whose virtual class is a monic polynomial in the Lefschetz motive. Then, the sequence $\{X^n\}_n$ is s.m.r.s. 
\end{coro}

\begin{proof}
    Let 
    $$[X]=\sum_{i=0}^da_i\q^i-\sum_{j=0}^lb_j\q^j$$
    with $a_d=1$ and $a_i,b_j\geq0$ for all $i,j$. Let $Y:=\bigsqcup_{i=0}^da_i\aA^i$ and $Z=\bigsqcup_{j=0}^lb_j\aA^j$. By Theorem \ref{thm:union is s.m.r.s.}, the sequence $\{X^n\}_n$ is s.m.r.s. if and only if $\{Y^n\}_n$ is s.m.r.s. But, again by Theorem \ref{thm:union is s.m.r.s.}, this holds if and only if $\{(\aA^d)^n\}_n$ is s.m.r.s., which is true by Example \ref{ex:afine}.
\end{proof}

% As it happens with cartesian powers, both, configuration spaces of points and of orbits also satisfy that for any two varieties ($G$-varieties in the case of configuration spaces of orbits) $X$ and $Y$, there are isomorphisms of $S_n$-varieties
 As it happens with Cartesian powers, the configuration spaces of points also satisfy that for any two varieties $X$ and $Y$, there are isomorphisms of $S_n$-varieties
 $$C_n(X\sqcup Y)\cong\bigsqcup_{i=0}^n\Ind_{S_i\times S_{n-i}}^{S_n}\left(C_i(X)\times C_{n-i}(Y)\right).$$
% and
% $$C_n(X\sqcup Y,B)\cong\bigsqcup_{i=0}^n\Ind_{S_i\times S_{n-i}}^{S_n}\left(C_i(X,B)\times C_{n-i}(Y,B)\right).$$

% \Marci{TODO: Not true apparently}

 Indeed, we can restrict the decomposition of $(X\sqcup Y)^n$ (as in Theorem \ref{thm:union is s.m.r.s.}) to the open locus of pairwise distinct entries. On the piece $X^i\times Y^{n-i}$, distinctness is required only within each factor, since a point of $X$ cannot equal a point of $Y$; hence this piece restricts to $C_i(X)\times C_{n-i}(Y)$.

Therefore, the same proofs as for Cartesian powers yield the following results:

\begin{thm}\label{thm:Cn(union) is s.m.r.s.}
     Let $X$ and $Y$ be two varieties with $\dim X>\dim Y$. Then the sequence $\{C_n(X\sqcup Y)\}_n$ is s.m.r.s if and only if $\{C_n(X)\}_n$ is s.m.r.s.\qed
 \end{thm}

 In fact, we prove a stronger result on the configuration spaces of fibers in the next section.

% \begin{coro}\label{coro:Cn(X) is stable}
%     Let $X$ be a variety (resp. $G$-variety) whose virtual class is a monic polynomial in the Lefschetz motive. Then, the sequence $\{C_n(X)\}_n$ (resp. $\{C_n(X,G)\}_n$) is s.m.r.s. 
% \end{coro}

% \Marci{TODO: do we need this?}

\section{Motivic stability of configuration spaces of fibers}

In this section, we prove Theorem \ref{thm:main}.

We start by introducing some notation. Recall that a \emph{set partition} of a set $A=\{a_1,\ldots, a_n\}$ is a decomposition $\pi=\{A_1,\dots,A_l\}$ of $A$ into disjoint subsets $A_i$ such that $A=\sqcup_{i=1}^lA_i$ and $|A_1|\geq|A_2|\geq\cdots\geq |A_l|$. To each set partition $\pi$ we can associate an integer partition $[\pi]=(|A_1|,|A_2|,\ldots,|A_l|)$ called the \emph{shape} of $\pi$. The set of all partitions of a set $A$ form a poset with the relation of refinement, i.e.\ $\pi_1\leq\pi_2$ if all the subsets of $\pi_2$ are disjoint unions of the subsets of $\pi_1$. We denote by $\Pi_n$ this poset, by $\hat{0}:=\{(a_1),(a_2),\ldots,(a_n)\}$ the minimal element, and by $\hat{1}:=\{(a_1,a_2,\ldots,a_n)\}$ the maximal one.

In this work, we will be interested in sets of the form $\underline{n}:=\{1,2,\ldots,n\}$ for a positive integer $n$. Given a set partition $\pi=(\underline{m}_1,\ldots,\underline{m}_l)$ of a set $\underline{m}$ with $m\leq n$, we define a set partition of $\underline{n}$ by
$$\pi(\underline{n}):=\{\underline{m}_1,\ldots,\underline{m}_l,(m+1),\ldots,(n)\}.$$
Observe that the shape of this new set partition is the integer partition
$$[\pi(\underline{n})]=[\pi](n),$$
where for an integer partition $\lambda=(\lambda_1,\ldots,\lambda_l)$ of $m\leq n$, $\lambda(n)$ denotes the partition of $n$ given by $(\lambda_1,\ldots,\lambda_l,1,\ldots,1)$.

Consider a variety $X$ and a map $f:X\to B$ to a base variety. We consider the configuration space of fibers
\[C_n(X,B)=\{(x_1,...,x_n)\in X^n: f(x_i)\ne f(x_j) \forall i\ne j\}.\]
First, we explain how to obtain the virtual class of the configuration space of fibers from the varieties 
\[Y_k:=X\times_B...\times_BX\]
where the product is taken $k$ times. 

For this, we introduce the generalizations of the varieties $Y_k$ for any partition. Let $\pi$ be a partition of $\{1,...,n\}$, and consider the varieties of the form
\[Y_\pi:=\{(x_1,...,x_n)\in X^n:f(x_i)=f(x_j)\mbox{ if }i\mbox{ and }j\mbox{ are in the same block of }\pi \}.\]
Note that if $\pi$ is the trivial partition $\hat{0}:=\{(1)(2)...(n)\}$, then $Y_{\hat{0}}=X^n$, and for any partition $\pi=\{\underline{n}_1,\ldots,\underline{n}_l\}$, $Y_\pi=Y_{|\underline{n}_1|}\times\cdots\times Y_{|\underline{n}_l|}$. The following result will be very useful later:

\begin{lema}\label{lma:dimYpi}
    Let $m\leq n$ and let $\pi$ be a set partition of $\underline{m}$ with no singletons (i.e.\ $|\underline{m}_i|>1$ for all $\underline{m}_i\in \pi$). Suppose that for every $b\in B$, we have $\dim X>\dim X_b$. Then,
    $$\dim Y_{\pi(\underline{n})}-n\dim X\leq -\frac{m}{2}.$$
\end{lema}

\begin{proof}
    Since $f$ for every $b\in B$ it holds $\dim X>\dim X_b$, we have $\dim(X\times_B X)\leq 2\dim X-1$, and by induction, $\dim Y_k \leq k\dim X-(k-1)$. Therefore,
    \begin{align*}
        \dim Y_{\pi(\underline{n})}-n\dim X=&\dim(Y_{\pi}\times X^{n-m})-n\dim X\\
        =&\dim Y_\pi-m\dim X\\
        \leq&|\underline{m}_1|\dim X-(|\underline{m}_1|-1)+\cdots+|\underline{m}_l|\dim X-(|\underline{m}_l|-1)-m\dim X\\
        =&l-m.
    \end{align*}
    Since $\pi$ has no singletons, it must be $l\leq m/2$, and the result holds.
\end{proof}

Similarly, we can define a variant of the configuration space of fibers for any partition. Let $\pi$ be a partition and we define
\[C_\pi(X,B)=\{(x_1,...,x_n)\in X^n: f(x_i)=f(x_j)\mbox{ if and only if }i,j\mbox{ lie in the same block of }\pi\}.\]
Note again that if $\pi=\hat{0}$, then $C_{\hat{0}}(X,B)=C_n(X,B)$. We see that we have a stratification of $Y_\pi$ as
\[Y_\pi=\bigsqcup_{\rho\geq \pi} C_\rho(X,B).\]
Thus, in the Grothendieck ring of varieties, we have that
\[[Y_\pi]=\sum_{\rho\geq \pi}[C_\rho(X,B)].\]
Using M\"obius-inversion on lattices, we get that
\[[C_\pi(X,B)]=\sum_{\rho\geq \pi}\mu(\pi, \rho)[Y_\rho]\]
where the M\"obius-functions are defined as $\mu(\pi, \pi)=1$ and $\mu(\pi, \rho)=-\sum_{\rho> \nu\geq \pi} \mu(\pi, \nu)$. In fact, we have that 
\[\mu(\hat{0}, \rho)=\prod_{C\in \rho}(-1)^{|C|-1}(|C|-1)!\] 
where $C$ runs over the blocks of $\rho$ (see \cite[Example 3.10.4 or Sections 3.7-3.10]{Stanley_2011} or, in the case of configuration spaces, see Section 2 of \cite{petersen2017spectral}). This implies that
\[[C_n(X,B)]=\sum_{\rho\in \Pi_n}\mu(\hat{0}, \rho)[Y_\rho]=\sum_{\rho\in \Pi_n}\prod_{C\in \rho}(-1)^{|C|-1}(|C|-1)![Y_\rho].\]

\begin{remark}
    Consider the Grothendieck ring, $\mathrm{K}_0(\mathbf{Var}/B)$, that is the free Abelian group generated by isomorphism classes of varieties over $B$ with respect to scissor relations. We have a forgetful map $\phi: \mathrm{K}_0(\mathbf{Var}/B)\to \KVar$ by forgetting the base $B$. Let $c\in \mathrm{K}_0(\mathbf{Var}/B)$ be a class. We can define the classes $Y^c_{\pi}$ for a partition $\pi=\{\underline n_1, ...,\underline n_l\}$ as $\phi(c^{|\underline{n}_1|})\cdot ...\cdot \phi(c^{|\underline{n}_l|})$ where the multiplication $\cdot$ happens in $\KVar$, but the power operations, $c^{|\underline{n}_i|}$ happen in $\mathrm{K}_0(\mathbf{Var}/B)$. This provides well-defined operations $\mathrm{K}_0(\mathbf{Var}/B)\to \KVar$ (as maps of sets).
    \end{remark}

     Using the description of $[C_\pi(X,B)]=\sum_{\rho\geq \pi}\mu(\pi, \rho)[Y_\rho]$ we obtain the following statement.

    \begin{coro}
        There exists a map of sets  \[\mathcal{C}_n(-, B): \mathrm{K}_0(\mathbf{Var}/B)\to \KVar\]
    so that for a $B$-variety $X$ with virtual class $[X]\in \mathrm{K}_0(\mathbf{Var}/B)$, we have
    \[\mathcal{C}_n([X],B)=[C_n(X,B)].\]
    \end{coro}

Now, we add the $S_n$-equivariant structure to the formula of $[C_n(X,B)]$. We follow \cite[Sections 4 and 5]{assaf20}. Using \cite[Proposition 3.8.5]{Stanley_2011}, we have an alternative description of the M\"obius-function 
\[\mu(\widehat{0}, \rho)=\sum_{r\geq 0}(-1)^r c_r(\widehat{0}, \rho)\]
where $c_r(\widehat{0}, \rho)$ denotes the number of paths from $\widehat{0}$ to $\rho$ of length $r$, i.e 
\[c_r(\widehat{0},\rho):=\#\{\widehat{0}=\pi_0<\pi_1<...<\pi_r=\rho\}.\]
Note that $S_n$ acts on both the partitions, $\pi$, and also on the paths of fixed length. Once $\rho$ is fixed, $S_\rho$ acts on the paths from $\widehat{0}$ to $\rho$, we denote the corresponding $S_\rho$-representation by $C_r(\widehat{0}, \rho)$ (as a set). 
% We note that the class corresponding to $\sum_{r\geq 0} (-1)^r [\Q[C_r(\widehat{0}, \rho)]]$ in the representation ring is the equivariant variant of $\mu(\widehat{0}, \rho)$. 
Similar to \cite[Theorem 5.1]{assaf20}, we obtain that

\[[C_n(X,B)]^{S_n}=\sum_{[\rho]\in \Pi_n/S_n}\sum_{r\geq 0}(-1)^r [\Ind_{S_\rho}^{S_n}(C_r(\widehat{0}, \rho)\times Y_\rho)]^{S_n}\]

where the summation goes over the equivalence classes of partition modulo the $S_n$-action and $S_\rho$ denotes the stabilizer subgroup of the set partition $\rho$.

% \[[C_n(X,B)]^{S_n}=\sum_{[\rho]} \Ind_{S_\rho}^{S_n}(\mu^{eq}(\widehat{0}, \rho)\otimes_\Q [Y_\rho]^{S_\rho}) \]

% where the summation goes over the equivalence classes of partition modulo the $S_n$-action and $S_\rho$ denotes the stabilizer subgroup of the partition $\rho$.

\begin{lema}\label{lma:Srho}
    Let $m\leq n$ and let $\rho$ be a partition of $\underline{m}$ with no singletons. Then, $S_{\rho(\underline{n})}=S_\rho\times S_{n-m}$.
\end{lema}

\begin{proof}
    It is obvious that $S_\rho\times S_{n-m}$ stabilizes $\rho(\underline{n})$. In the other way around, if a permutation $\sigma\in S_n$ stabilizes $\rho(\underline{n})$, then, since $\rho$ has no singletons, $\sigma$ must permute the elements $m+1,\ldots, n$. Thus, we can write $\sigma=(\sigma_1,\sigma_2)\in H\times S_{n-m}$ for a subgroup $H<S_m$. In particular, $\sigma_1$ acts on $\rho$ and $\sigma_2$ acts on $\{(m+1),\ldots,(n)\}$ and, since $\sigma$ stabilizes $\rho(\underline{n})$, $\sigma_1$ must stabilize $\rho$, so $\sigma=(\sigma_1,\sigma_2)\in S_{\rho}\times S_{n-m}$.
\end{proof}

\begin{ex}
    Consider $n=3$, and the set partitions $\widehat{0}=\{(1), (2), (3)\}$, $\rho=\{(12),(3)\}$, $\widehat{1}=\{(1,2,3)\}$. In this case, we have that
    \[c_1(\widehat{0}, \widehat{1})=1, \quad c_2(\widehat{0}, \widehat{1})=3\]
    and 
    \[c_1(\widehat{0}, \rho)=1.\]
    The corresponding $S_3$-representation for $c_2(\widehat{0}, \widehat{1})$ is the 3-dimensional representation that is the direct sum of the trivial representation and the standard representation. Therefore, 
    \[[C_3(X,B)]^{S_3}=[X^3]^{S_3}-[\Ind_{S_2\times S_1}^{S_3}(Y_2\times X)]+[C_2(\widehat{0}, \widehat{1})\times Y_3]-[Y_3].\]
    Forgetting the action, we obtain that
    \[[C_3(X,B)]=[X^3]-3[Y_2][X]+2[Y_3].\]
\end{ex}

\begin{lema}\label{lma:pi to |pi|}
   Let $m\leq n$ be two positive integers and let $\rho$ be a set partition of $\underline{m}$. Let $Y$ be an $S_{\rho}$-variety and $Z$ be an $S_{n-m}$-variety. Then
    $$\left[\Ind_{S_{\rho}\times S_{n-m}}^{S_{m}\times   S_{n-m}}(Y\times Z)\right]^{S_{m}\times  S_{n-m}}=\left[(\Ind_{S_{\rho}}^{S_{m}}Y)\times Z\right]^{S_{m}\times  S_{n-m}}.$$
\end{lema}

\begin{proof}
    The morphism 
    $$\phi:S_{m}\times S_{n-m}\times Y\times Z\to S_{m}\times Y\times Z$$
    given by
    $$(\sigma_{m},\sigma_{n-m},y,z)\mapsto (\sigma_{m},y,\sigma_{n-m}z)$$
    is equivariant for the action of $S_\rho\times S_{n-m}$ on $S_{m}\times S_{n-m}\times Y\times Z$ by $(\tau_{\rho},\tau_{n-m})\cdot(\sigma_{m},\sigma_{n-m},y,z)=(\sigma_{m}\tau_{\rho}^{-1},\sigma_{n-m}\tau_{n-m}^{-1},\tau_{\rho}\cdot y,\tau_{n-m}\cdot z)$ and the action of $S_\rho$ on $S_{m}\times Y\times Z$ by $\tau_\rho\cdot(\sigma_{m},y,z)=(\sigma_{m}\tau_\rho^{-1},\tau_\rho\cdot y,z)$, so it descends to a morphism
    $$\overline{\phi}:(S_{m}\times S_{n-m}\times Y\times Z)/S_{\rho}\times S_{n-m}\to (S_{m}\times Y\times Z)/S_\rho=\left((S_{m}\times Y)/S_\rho\right)\times Z.$$
    The morphism $\phi$ is also $S_{m}\times S_{n-m}$-equivariant, where the action on $S_{m}\times S_{n-m}\times Y\times Z$ is given by left multiplication on the factors $S_{m}\times S_{n-m}$ and the action on $S_{m}\times Y\times Z$ is given by $(\tau_{m},\tau_{n-m})\cdot(\sigma_{m},y,z)=(\tau_{m}\sigma_{m},y,\tau_{n-m}\cdot z)$. Thus, $\overline{\phi}$ is also $S_{m}\times S_{n-m}$-equivariant for the induced action in the quotients, and one can check that it is also bijective, from where the equality of equivariant virtual classes follows.
\end{proof}

The statement above has the following important corollary.

\begin{coro}\label{coro:stability of Ind}
    Let $\rho$ be a set partition and let $Y$ be an $S_\rho$-variety. Let $X$ be an algebraic variety so that the sequence $\{X^n\}_n$ is s.m.r.s. Then, the sequence $\{\Ind_{S_\rho\times S_n}^{S_{|[\rho]|+n}}(Y\times X^n)\}_n$ is s.m.r.s. In particular, if $X$ is a variety whose virtual class is a monic polynomial in the Lefschetz motive, then the sequence $\{\Ind_{S_\rho\times S_n}^{S_{|[\rho]|+n}}(Y\times X^n)\}_n$ is s.m.r.s.
\end{coro}

\begin{proof}
    By Lemma \ref{lma:pi to |pi|} and Lemma \ref{lem:chainresind}, we have
    \begin{equation}\label{eq:ind YxX^n}
    \begin{aligned}
        [\Ind_{S_\rho\times S_n}^{S_{|[\rho]|+n}}(Y\times X^n)]^{S_{|[\rho]|+n}}=&\Ind_{S_{|[\rho]|}\times S_n}^{S_{|[\rho]|+n}}[\Ind_{S_{\rho}\times S_n}^{S_{|[\rho]|}\times S_n}(Y\times X^n)]^{S_{|[\rho]|}\times S_n}\\
        =&\Ind_{S_{|[\rho]|}\times S_n}^{S_{|[\rho]|+n}}[(\Ind_{S_{\rho}}^{S_{|[\rho]|}}Y)\times X^n]^{S_{|[\rho]|}\times S_n}
    \end{aligned}
    \end{equation}
    and the result follows from Proposition \ref{prop:stability of Ind}. The second statement follows from Corollary \ref{coro:Xn is stable}.
\end{proof}

We are ready to prove Theorem \ref{thm:B}.

\begin{thm}\label{thm:converg of fiber conf}
    Let $X$ be an algebraic variety such that the sequence $\{X^n\}_n$ is s.m.r.s. Let $f:X\to B$ be a morphism such that $\dim X_b<\dim X$ for all points $b\in B$. Then, the configuration space of fibers is s.m.r.s.
\end{thm}

\begin{proof}
Let $\rho$ be a set partition and let $n\geq |[\rho]|=m$.
% We take a representative of $\rho$ so that the singletons in the partition $\rho$ only appear after the index $|[\rho]|$. In other words, $\rho$ is a set partition of $m$ with $n-m$ singletons in the end.

The $S_{\rho(\underline{n})}$ representation $C_r(\widehat{0}_n, \rho(\underline{n}))$ is obtained via the $S_\rho$ representation on $C_r(\widehat{0}_m, \rho)$ where we denoted the minimal element of the set partition of $m$ by $\widehat{0}_m$. Furthermore, since the sets $C_r(\widehat{0}, \rho)$ are finite sets, we have that the dimensions of the varieties $C_r(\widehat{0}, \rho)\times Y_\rho$ and $Y_\rho$ are equal. Therefore, if we write
    
$$\left[\Ind_{S_{\rho(\underline{n})}}^{S_n}\left(C_r(\widehat{0}, \rho(\underline{n}))\times Y_{\rho(\underline{n})}\right)\right]^{S_{\rho(\underline{n})}}=\sum_\lambda a^{\rho(\underline{n})}_{\lambda[n]}V_{\lambda[n]},$$
we have, by Lemma \ref{lma:dimYpi}, that
\begin{equation}\label{eq:top dim}
\dim a^{\rho(\underline{n})}_{\lambda[n]}-n\dim X\leq \dim Y_{\rho(\underline{n})}-n\dim X\leq -\frac{|[\rho]|}{2},
\end{equation}
since induction does not affect the dimension of the varieties.

    Let $k\in \Z^+$. If $|[\rho]|=m\geq 2k$, equation(\ref{eq:top dim}) gives us
    $$\dim a^{\rho(\underline{n})}_{\lambda[n]}-n\dim X\leq -k,$$
    so
    $$\frac{a^{\rho(\underline{n})}_{\lambda[n]}}{q^{n\dim X}}\in F_{-k}\mathcal{M}_q.$$
    We can write
    \begin{align*}[C_n(X,B)]^{S_n}=&\sum_{[\rho]\in \Pi_n/S_n}\sum_{r\geq 0}(-1)^r\left[\Ind_{S_{\rho(\underline{n})}}^{S_n}\left(C_r(\widehat{0}, \rho)\times Y_{\rho(\underline{n})}\right)\right]^{S_n}\\
    =&\sum_{|[\rho]|\geq 2k}\sum_{r\geq 0}(-1)^r\left[\Ind_{S_{\rho(\underline{n})}}^{S_n}\left(C_r(\widehat{0}, \rho)\times Y_{\rho(\underline{n})}\right)\right]^{S_n}\\
    &+\sum_{[\rho]<2k}\sum_{r\geq 0}(-1)^r\left[\Ind_{S_{\rho(\underline{n})}}^{S_n}\left(C_r(\widehat{0}, \rho)\times Y_{\rho(\underline{n})}\right)\right]^{S_n}.
    \end{align*}
    By the discussion above, to prove the dominance of small partitions, we just need to show that for $n\geq |\lambda|+\lambda_1$ big enough, we have
    \begin{equation}\label{eq:coeffs in Fk}
    \frac{a^{\rho(\underline{n})}_{\lambda[n]}}{q^{n\dim X}}\in F_{-k}\mathcal{M}_q
    \end{equation}
    for $|[\rho]|<2k$. But Lemma \ref{lma:Srho} gives us that for each set partition $\rho$,
    $$\left[\Ind_{S_{\rho(\underline{n})}}^{S_n}\left(C(\hat{0},\rho)\times Y_{\rho(\underline{n})}\right)\right]^{S_n}=\left[\Ind_{S_{\rho}\times S_{n-|[\rho]|}}^{S_n}\left(\left(C(\hat{0},\rho)\times Y_{\rho}\right)\times X^{n-|[\rho]|}\right)\right]^{S_n}.$$
    Now, Corollary \ref{coro:stability of Ind} states that each of these sequences is s.m.r.s.. Since $\dim Y_\rho\times X^{n-|[\rho]|}\leq n\dim X$, and, since there is only a finite number of set partitions with $|[\rho]|<2k$, we can find $N$ big enough so that if $n\geq|\lambda|>N$, equation (\ref{eq:coeffs in Fk}) is satisfied for all partitions with $|[\rho]|<2k$. 
    
    Since $[C_n(X,B)]_{\lambda[n]}$ is a finite signed sum of the sequences above, we get that the sequence 
    \[\left\{\frac{[C_n(X,B)]_{\lambda[n]}}{q^{n\dim X}}\right\}_n\] is a Cauchy sequence, proving the strong motivic representation stability.
\end{proof}

The theorem above together with Corollary \ref{coro:Xn is stable} imply the following statement.

\begin{coro}\label{cor:monicsmrs}
    Let $X$ be an algebraic variety whose virtual class is a monic polynomial in the Lefschetz motive. Let $f:X\to B$ be a morphism that is not constant on an irreducible component of $X$ of maximal dimension. Then, the sequence of configuration spaces of fibers $\{C_n(X,B)\}_n$ is s.m.r.s.\qed
\end{coro}

We conclude this section by proving the reverse implication of Theorem \ref{thm:converg of fiber conf}. The theorem below and Theorem \ref{thm:converg of fiber conf} together provide Theorem \ref{thm:main}.

\begin{thm}
    Let $X$ be an algebraic variety with a map $f:X\to B$ so that $\dim X_b<\dim X$ for all $b\in B$. Then, if the sequence of configuration spaces of fibers $\{C_n(X,B)\}_n$ is s.m.r.s, then $\{X^n\}_n$ is also s.m.r.s.
\end{thm}

\begin{proof}
We start by introducing some notation. Let $\pi$ be a set partition of $n$ so that there are $n-m$ entries that are singletons, and $m$ entries that are partitioned without singletons. We denote the partition corresponding to the $m$ entries by $\rho_\pi$, and the partition of $n-m$ into singletons by $\nu_\pi$. Consider the algebraic variety
\[Z_\pi=Y_{\rho_\pi} \times C_{\nu_\pi}(X,B).\]
Note that abstractly, $Z_\pi=Y_{\rho_\pi}\times C_{n-m}(X,B)$. We will stratify $X^n$ according to the $Z_\pi$ varieties. To do so, we establish the relation between $C_\pi(X,B)$ and $Z_\pi$. Note that in $Z_\pi$, the singletons have different images under $f:X\to B$, but a singleton and the larger blocks may have the same images. Therefore, we introduce the following notation $\pi\to \sigma$ on set partitions $\pi<\sigma$ if every block of $\sigma$ contains at most one singleton of $\pi$. Note that $\pi\to \sigma$ is not transitive!

Using this notation and the discussion above, we have the following stratification of $Z_\pi$:
\[Z_\pi=C_\pi\sqcup \bigsqcup_{\pi\to \sigma}C_\sigma,\]
where for simplicity we have written $C_\pi$ to denote $C_\pi(X,B)$ and similarly with $C_\sigma$. We apply this stratification repeatedly
\[[C_\pi]=[Z_\pi]-\sum_{\pi\to \sigma}[C_\sigma]=[Z_\pi]-\sum_{\pi\to \sigma}[Z_\sigma]+\sum_{\pi\to \sigma}\sum_{\sigma\to \nu}[C_\nu]=...=\sum_{r\geq 0}(-1)^r \sum_{\pi\to \pi_1\to...\to\pi_r}[Z_{\pi_r}].\]
Therefore, we have the following result using the relation between $X^n$ and the $C_\pi$
\[[X^n]=\sum_{r\geq 0}(-1)^r\sum_{\pi_0\in \Pi_n}\sum_{\pi_0\to \pi_1\to...\to \pi_r}[Z_{\pi_r}]=\sum_{r\geq 0}(-1)^r\sum_{\pi_0\in \Pi_n}\sum_{\pi_0\to \pi_1\to...\to \pi_r}[Y_{\rho_{\pi_r}}][C_{\nu_{\pi_r}}].\]
Now, we do this stratification in a way that is $S_n$-equivariant in a similar way that was done before. For that consider the $S_{\rho}$-sets
\[d_{\rho,r}:=\{\pi_0\to\pi_1\to...\to \pi_r=\rho\}.\]
Note that $r$ can vary and that $\pi_0$ can be arbitrary. For each $r$ consider and each $m$ consider
\[D_{m,r}:=\sum_{[\rho]\in \Pi_m/S_m}[\Ind_{S_\rho}^{S_m}(d_{\rho,r}\times Y_\rho)].\]
Note that $\dim D_{m,r}-m\dim X\leq -\frac{m}{2}$ using Lemma \ref{lma:dimYpi}.

With a similar argument as before, we have that
\[[X^n]^{S_n}=\sum_{m=0}^n\sum_{r\geq 0}(-1)^r [\Ind_{S_m\times S_{n-m}}^{S_n}(D_{m,r}\times C_{n-m}(X,B))].\]
Using that the sequence of $\{C_{n}(X,B)\}_n$ is s.m.r.s and that $D_{m,r}$ are fixed with small dimensions, we can rerun the proof of Theorem \ref{thm:converg of fiber conf} implying our result.    
\end{proof}

\section{Hodge-Deligne realization}

Let $k=\C$. In this section, we prove that the strong motivic representation stability for a sequence of complex varieties $\{X_n\}_n$ implies the representation stability of equivariant E-polynomial.

We begin by explaining the connection between motivic representation stability and representation stability of mixed Hodge cohomology groups. The E-polynomial motivic measure of the Grothendieck ring of varieties factors through the Grothendieck ring of mixed Hodge structures
\[\KVar\xrightarrow{D} \mathrm{K}_0(\MHS{})\xrightarrow{E} \Z[u^{\pm 1},v^{\pm 1}]\]
where $D$ sends a variety $X$ to the alternating sum of the mixed Hodge structures (defined by Deligne \cite{PMIHES_1971__40__5_0, PMIHES_1974__44__5_0}) on the compactly supported cohomology of $X$
\[D:[X]\mapsto \sum_i (-1)^i [H^i_c(X, \Q)].\]
The second map, $E$, assigns the E-polynomial of a mixed Hodge structure
\[(V, F^\bullet ,W_{\bullet})\mapsto \sum_{p,q} \dim_{\C} \gr^p_F\gr_{p+q}^W (V \otimes \C)u^pv^q.\]
The maps $D$ and $E$ are equivariant with respect to group actions, meaning that if the complex variety $X$ is equipped with an action of a finite group $G$, each compactly supported cohomology group, $H_c^i(X, \Q)$ carries a natural mixed Hodge structure that is compatible with the $G$-action, and thus we obtain an equivariant mixed Hodge structures motive 
\[D_G:\mathrm{K}_0(G-\mathbf{Var}_{\C})\to \mathrm{K}_0(G-\MHS{} )\]
from the Grothendieck ring of varieties with a $G$-action to the Grothendieck ring of the category of mixed Hodge structures with a $G$-action, $G-\MHS{}$; and similarly, we have an equivariant E-polynomial map
\[E_G:\mathrm{K}_0(G-\MHS{})\to R_\C(G)[u^{\pm 1},v^{\pm 1}]\]
sending
\[(V, F^\bullet ,W_{\bullet})\mapsto \sum_{p,q} [\gr^p_F\gr_{p+q}^W (V \otimes \C)]u^pv^q\in R_\C(G)[u,v]\]
where $[\gr^p_F\gr_{p+q}^W (V \otimes \C)]$ is the class of the $G$-representation of the complexified piece.

In the case, when $G$ admits a very good set of conjugacy classes,  equivariant mixed Hodge structures canonically decompose with respect to rational representations of $G$, providing a homomorphism of Abelian groups 
\[\Phi:\mathrm{K}_0(G-\MHS{})\to \mathrm{K}_0(\MHS{})\otimes_{\Z}R_\Q(G).\]
Explicitly, a mixed Hodge structure $H\in G-\MHS{}$ can be decomposed as
\[H=\bigoplus_{\rho\in Irr_{\Q}(G)}H_{(\rho)}\]
with respect to the irreducible rational representation of $G$ where the direct summands, $H_{(\rho)}$, are given by 
\[H_{(\rho)}=\Hom_{\Q[G]}(\rho, H)\otimes_\Q \rho\]
(see \cite{hablicsek2025motivic} for more details). We note that here we endowed $\rho$ with the mixed Hodge structure of type $(0,0)$, and thus the vector spaces $\Hom_{\Q[G]}(\rho, H)$ are endowed with mixed Hodge structures.

In the case of $G=S_n$, the complexification map $c_{S_n}:R_\Q(S_n)\to R_\C(S_n)$ is an isomorphism between representation rings: the complexification $V_{\lambda}\otimes_\Q \C$ of the Specht modules are irreducible complex representations. In particular, we obtain a homomorphism of Abelian groups
\[(\id\otimes c_{S_n})\circ\Phi:\mathrm{K}_0(G-\MHS{})\to \mathrm{K}_0(\MHS{})\otimes_{\Z}R_\C(G).\]
The mixed Hodge structure on the rational vector space, $\Hom_{\Q[G]}(\rho, H)$, 
%in the decomposition 
%\[H=\bigoplus_{\rho \in Irr_{\Q}(G)}\Hom_{\Q[G]}(\rho, H)\otimes_\Q \rho\]
satisfies
\[\Hom_{\Q[G]}(\rho, H)\otimes_\Q\C=\Hom_{\C[G]}(\rho\otimes_\Q\C, H\otimes_\Q\C)\]
and 
\[\gr^p_F\gr^W_{p+q}(\Hom_{\Q[G]}(\rho, H)\otimes_\Q \C)=\Hom_{\C[G]}(\rho\otimes_\Q\C, \gr^p_F\gr^W_{p+q}H\otimes_\Q\C)\]
providing a commutative square
\[\begin{tikzcd}
            \mathrm{K}_0(S_n-\MHS{} ) \ar[d, 
        "E_{S_n}"]\ar[r, "(\id\otimes c_{S_n})\circ \Phi"]& \mathrm{K}_0(\MHS{})\otimes_{\Z}R_\C(S_n)\ar[d, "E\otimes \id"]\\
        R_\C(S_n)[u^{\pm 1},v^{\pm 1}]\ar[r, "\id"] & R_\C(S_n)[u^{\pm 1},v^{\pm 1}]. 
\end{tikzcd}\]

Furthermore, similarly as for the case of $\Phi$, we have a complexified version of the Motivic Decomposition Theorem \cite[Theorem 2.18]{hablicsek2025motivic} provided by the sequence of maps
 \[\mathrm{K}_0(S_n-\mathbf{Var}_k)\to \KVar\otimes_\Z R_\Q(S_n)\xrightarrow {\id\otimes c_{S_n}} \KVar\otimes_\Z R_\C(S_n)\]
where the first map is the motivic decomposition and the second map is given by the complexification.

It is shown in \cite[Theorem 2.33]{hablicsek2025motivic} that the motivic decomposition respects the mixed Hodge structure realization, meaning that the following square is commutative
\[
    \begin{tikzcd}
        \mathrm{K}_0(S_n-\mathbf{\Var}_\C)\ar[r, "(-^{S_n})"]\ar[d, "D_{S_n}"] & \mathrm{K}_0(\mathbf{\Var}_\C)\otimes_{\Z} R_\Q(S_n)\ar[d, "D\otimes \id"]\\
        \mathrm{K}_0(S_n-\MHS{} ) \ar[r, "\Phi"]& \mathrm{K}_0(\MHS{})\otimes_{\Z}R_\Q(S_n).
    \end{tikzcd}
\]

The discussion above yields the following result.

% complexification is compatible with mixed Hodge structures equipped with a group action.

% \begin{lema}\label{lem:equimhs}
%     Let $G$ be a finite group, $\rho$ an irreducible rational representation of $G$, and $H$ a $G$-equivariant mixed Hodge structure. We endow $\rho$ with the mixed Hodge structure of type $(0,0)$. Then, the rational vector space $\Hom_{\Q[G]}(\rho, H)$ has a natural mixed Hodge structure and
%     \[\Hom_{\Q[G]}(\rho, H)\otimes_\Q\C=\Hom_{\C[G]}(\rho\otimes_\Q\C, H\otimes_\Q\C).\]
%     Moreover, 
%     \[gr^p_Fgr^W_{p+q}(\Hom_{\Q[G]}(\rho, H)\otimes_\Q \C)=\Hom_{\C[G]}(\rho\otimes_\Q\C, gr^p_Fgr^W_{p+q}H\otimes_\Q\C).\]
% \end{lema}

% \begin{proof}
%     \Marci{TODO}
% \end{proof}

% Similarly to \cite[Theorem 2.33]{hablicsek2025motivic}), we obtain the following result.
  % \[
  %   \begin{tikzcd}
  %       \mathrm{K}_0(S_n-\mathbf{\Var}_\C)\ar[r, "-^{S_n}\otimes c_{S_n}"]\ar[d, "D_{S_n}"] & \mathrm{K}_0(\mathbf{\Var}_\C)\otimes_{\Z} R_\C(S_n)\ar[d, "D\otimes \id"]\\
  %       \mathrm{K}_0(S_n-\MHS{})\ar[r, "\Phi\otimes c_{S_n}"]& \mathrm{K}_0(\MHS{})\otimes_{\Z}R_\C(S_n).
  %   \end{tikzcd} \]

\begin{prop}\label{prop:comdiagram}
The following diagram is commutative.
     \[
    \begin{tikzcd}
        \mathrm{K}_0(S_n-\mathbf{\Var}_\C)\ar[r, "(\id\otimes c_{S_n})\circ(-^{S_n})"]\ar[d, "D_{S_n}"] & \mathrm{K}_0(\mathbf{\Var}_\C)\otimes_{\Z} R_\C(S_n)\ar[d, "D\otimes \id"]\\
        \mathrm{K}_0(S_n-\MHS{} ) \ar[d, 
        "E_{S_n}"]\ar[r, "(\id\otimes c_{S_n})\circ \Phi"]& \mathrm{K}_0(\MHS{})\otimes_{\Z}R_\C(S_n)\ar[d, "E\otimes \id"]\\
        R_\C(S_n)[u^{\pm 1},v^{\pm 1}]\ar[r, "\id"] & R_\C(S_n)[u^{\pm 1},v^{\pm 1}]. 
    \end{tikzcd} \]
\end{prop}

% \begin{proof}
%     The commutativity of the top half of the diagram follows from \cite[Theorem 2.33]{hablicsek2025motivic}) and the fact the complexification map $c_{S_n}$ is an isomorphism. 

%     For the lower half of the diagram, note that since $\MHS{}$ is an Abelian category, any object $H\in \MHS{}$ admits a decomposition
%     \[H=\bigoplus_{\rho\in Irr_{\Q}(S_n)}H_{(\rho)}\]
%     with respect to the irreducible rational representation of $G$ where the direct summands, $H_\rho$, are given by 
%     \[H_{(\rho)}=\Hom_{S_n}(\rho, H)\otimes_{\Hom_{S_n}(\rho,\rho)}\rho=\Hom_{S_n}(\rho, H)\otimes_\Q \rho.\]
%     Now, the commutativity of the lower half of the diagram follows from Lemma \ref{lem:equimhs}.
% \end{proof}

\subsection{Representation stability of E-polynomials}

We consider the completion of the ring $\Z[u,v, \frac{1}{uv}]$ with respect to the filtration $F_\bullet^{E}$ given by the powers of $\frac{1}{uv}$. We denote the completion of the localized ring with respect to this filtration by $\widehat{\Z[u,v, \frac{1}{uv}]}$ (the same way as $\widehat{\mathcal{M}_q}$ was defined). In other words, 
\[F_j^E=\bigoplus_{\substack{a,b\in \Z\\ \max{a,b}\leq j}} \Z u^av^b.\]

\begin{remark}
    We note that this completion is with respect to the dimension filtration and not with the weight filtration.
\end{remark}

The motivic measure $E\circ D:\KVar\to \Z[u,v]$ given by the E-polynomial induces a motivic measure $\widehat{\mathcal{M}_q}\to \widehat{\Z[u,v,\frac{1}{uv}]}$ from the completed localized Grothendieck ring of varieties to the completed localized ring of the two variable polynomial ring defined as
\[\frac{[X]}{q^t}\mapsto \frac{(E\circ D)(X)}{(uv)^t}.\]

Similarly, given a $G$-variety $X$, the equivariant E-polynomial provides a motivic measure $\mathrm{K}_0(G-\mathbf{Var}_k)\to \Z[u,v]\otimes_\Z R_{\C}(G)=R_{\C}(G)[u,v]$ that induces a motivic measure 
\[\widehat{E}:\widehat{\mathcal{M}^G_q}\to \widehat{\Z[u,v, \frac{1}{uv}]}\otimes_\Z R_{\C}(G)\] from the completed localized Grothendieck ring of $G$-varieties. Under the map $\widehat{E}$, we denote the coefficient of $[X]\in \widehat{\mathcal{M}^G_q}$ of the complexified Specht module $V_\lambda\otimes_\Q\C$ by $[X]^E_\lambda$.

Following Definition \ref{def:smrs}, we define representation stability of E-polynomials.

\begin{defi}
    Let $\{X_n\}_{n\in\N}$ be a sequence of $S_n$-varieties. We say that $\{X_n\}_n$ satisfies \emph{representation stability of E-polynomials} if 
    \begin{itemize}
        \item for every partition $\lambda$, the sequence
        \[\frac{[X_n]^E_{\lambda[n]}}{(uv)^{\dim X_n}}\]
        converges in $\widehat{\Z[u,v,\frac{1}{uv}]}$.
        \item for all $k<0$ there exists $M>0$ such that for any integer $n\in\Z$ and any partition $\lambda$ satisfying $n\geq |\lambda|+\lambda_1$ and $|\lambda|>M$ it holds that
    \[\left[\frac{X_n}{(uv)^{\dim X_n}}\right]_{\lambda[n]}^E\in F^E_k\widehat{\Z[u,v,\frac{1}{uv}]}.\]
    \end{itemize}
    
\end{defi}

We are ready to state the main theorem of this section. 

\begin{thm}\label{thm:smrsimpliesepolystability}
    Assume that the sequence $\{X_n\}_n$ is s.m.r.s. Then, the sequence $\{X_n\}_n$ also satisfies representation stability of E-polynomials. 
\end{thm}

\begin{proof}
    This is a consequence of Proposition \ref{prop:comdiagram}.  
\end{proof}

The theorem above implies that the configuration spaces of fibers satisfy representation stability of E-polynomials.

\begin{coro}
       Let $X$ be an algebraic variety whose virtual class is a monic polynomial in the Lefschetz motive. Let $f:X\to B$ be a morphism that is not constant on the (unique) irreducible component of $X$ of maximal dimension. Then, the configuration space of fibers satisfy representation stability of E-polynomials.
\end{coro}

\begin{proof}
    This is the consequence of Theorem \ref{thm:smrsimpliesepolystability} and Corollary \ref{cor:monicsmrs}.
\end{proof}

Another application of Theorem \ref{thm:smrsimpliesepolystability} connects the property of s.m.r.s to ordinary representation stability.

\begin{coro}\label{coro:purity}
    Let $\{X_n\}_n$ be a s.m.r.s sequence of smooth, proper and connected varieties so that $\lim_{n\to \infty}\dim X_n\to \infty$. Then, for any fixed non-negative integer $m$, there are only finitely many Specht modules $V_{\lambda[n]}$ present as direct summands in the $S_n$-vector space $H^m(X_n, \Q)$. Furthermore, the multiplicities of the Specht modules stabilize. The same holds for any Hodge summand $H^{p,q}(X_n)$ for fixed non-negative integers $p$ and $q$.
\end{coro}

\begin{proof}
    The rational vector spaces $H^m(X_n,\Q)$ and $H^{2\dim X_n-m}(X_n, \Q)$ are isomorphic as $S_n$-representations since $X_n$ is smooth,  proper and connected. The statement follows now from Theorem \ref{thm:smrsimpliesepolystability} and Proposition \ref{prop:comdiagram}.
\end{proof}

\section{Applications}
\subsection{The configuration space of orbits $C_n(\SL_2, \SL_2\sslash \SL_2)$}

Consider $\SL_2(k)$ with its action on itself via conjugation. In this case, the map to the quotient space $\SL_2\to \SL_2\sslash \SL_2$ can be identified with the trace map, hence the quotient $\SL_2\sslash \SL_2$ is isomorphic to $\aA^1$. The base space, $\aA^1$ can be stratified into three pieces: 
\begin{itemize}
    \item The point $\{2\}$ whose inverse image consists of the identity matrix and the Jordan matrices with eigenvalue 1. The virtual class of the inverse image is $q^2$.
    \item The point $\{-2\}$ whose inverse image consists of $-\Id\in \SL_2(k)$ and the Jordan matrices with eigenvalue -1. The virtual class of the inverse image is $q^2$.
    \item The open complement whose inverse image consists of matrices with distinct eigenvalues. The virtual class of the inverse image is $q^3-2q^2-q$.
\end{itemize}

Now, we consider the varieties
\[Y_n:=\SL_2\times_{\aA^1}\SL_2\times_{\aA^1}...\times_{\aA^1}\SL_2 \quad n\mbox{ times}.\]
These varieties can also be stratified with respect to the stratification of $\aA^1$. Over the points $\{2, -2\}$, we have a total contribution of $2q^{2n}$. Over the complement, we have a parametrization
\[\left\{(P_1, ... P_n, \lambda)\in (GL_2(k)/D)^n\times \GG_m\setminus \{\pm 1\}\right\}/(\Z/2\Z)\]
with the identification
\[\left\{(P_1, ... P_n, \lambda)\in (GL_2(k)/D)^n\times \GG_m\setminus \{\pm 1\}\right\}/(\Z/2\Z)\to Y_n\]
mapping 
\[(P_1,...,P_n, \lambda)\mapsto \left(P_1\left(\begin{array}{cc} \lambda & 0\\ 0 & \lambda^{-1}\end{array}\right)P_1^{-1},..., P_n\left(\begin{array}{cc} \lambda & 0\\ 0 & \lambda^{-1}\end{array}\right)P_n^{-1}\right)\in Y_n.\]
Here the action is given by $P_i\to P_i\left(\begin{array}{cc} 0 & 1\\ 1& 0\end{array}\right)$ and $\lambda\to \lambda^{-1}$. 

Using Motivic K\"unneth-formula \cite[Theorem 2.27]{hablicsek2025motivic}, we obtain that the virtual class of this stratum is
\[\frac{q-3}{2}(q^2+q)^n+\frac{q-1}{2}(q^2-q)^n\]
using that $[(\GL_2(k)/D)]^+=q^2$, $[(\GL_2(k)/D)]^-=q$ and that $[\GG_m\setminus \{\pm 1\}]^+=q-2$, $[\GG_m\setminus \{\pm 1\}]^-=-1$. Here, $[-]^+$ and $[-]^-$ denote the coefficient of the trivial and the sign representation in the motivic decomposition of the group $\Z/2\Z$. Indeed the motivic K\"unneth-formula can be applied, the class of the $\Z/2\Z$-variety $[\GG_m\setminus \{\pm 1\}]$ is a linear combination of projective spaces with linear $\Z/2\Z$-action (see \cite[Theorem 2.28]{hablicsek2025motivic}).

To summarize the above, we obtain that the virtual class of $Y_n$ is given by
\[[Y_n]=\frac{q-3}{2}(q^2+q)^n+\frac{q-1}{2}(q^2-q)^n+2q^{2n}.\]
Therefore, we can explicitly compute the virtual class of the low dimensional configuration spaces of orbits.

\begin{coro}
    The virtual class of the low dimensional configuration spaces of orbits for $\SL_2$ are the following.
    \[[C_2(\SL_2, \SL_2\sslash \SL_2)]=[\SL_2]^2-[Y_2]=q^6-q^5-2q^4+q^3+3q^2, \mbox{ and} \]
    \[[C_3(\SL_2, \SL_2\sslash \SL_2)]=[\SL_2]^3-3[Y_2][\SL_2]+2[Y_3]=\]
    \[=q^9-3q^8-q^7+6q^6+9q^5-15q^4-9q^3.\]
\end{coro}

Looking at the virtual classes of the configuration spaces of orbits we see that the sequence $\{C_n(\SL_2, \SL_2\sslash \SL_2)\}_n$ does not satisfy motivic stability. However, the sequence satisfies s.m.r.s. In fact, more is true.

\subsection{Configuration spaces of orbits of reductive groups}
Let $G$ be a connected complex reductive group.

\begin{lema}
    The virtual class $[G]\in\mathrm{K}(\mathbf{Var}_\C)$ is a monic polynomial in the Lefschetz motive.
\end{lema}

\begin{proof}
    Let $B$ be a fixed Borel subgroup of the reductive group $G$. The virtual class of $B$ is a monic polynomial in the Lefschetz motive. The Bruhat decomposition of a reductive group $G$ states that $G$ is the disjoint union of finitely many Bruhat cells, i.e double cosets of the form $BwB$. Moreover, this decomposition is $B$-equivariant. Each cell, $BwB$, is a product of an affine space and the Borel subgroup $B$, hence each quotient $BwB\sslash B$ can be identified with an affine space  (see \cite[Section 14.12]{borel2012linear} for more details). 
    
    To summarize the above, we get that the virtual class, $[G]$, is a polynomial in the Lefschetz motive. Since, $G$ is connected, we obtain our statement. 
\end{proof}

\begin{remark}
    Here $B$ denotes a Borel subgroup and not a base of a map of varieties.
\end{remark}

We consider the action of $G$ on $G$ via conjugation. As in the case of $\SL_2$, the quotient $G\sslash G$ can be identified with the quotient of a maximal torus with respect to the Weyl-group action, $T/W$. We call $C_n(G, G\sslash G)$ the configuration space of conjugacy classes of $G$.

\begin{thm}
    Let $G$ be a connected complex reductive group and consider the action of itself via conjugation. Then, the configuration spaces of conjugacy classes $\{C_n(G, G\sslash G)\}_n$ satisfy s.m.r.s.
\end{thm}

\begin{proof}
    If $G=1$, we are done. Otherwise, the fibers of the quotient map
\[G\to G\sslash G=T/W\]
are equidimensional of dimension $\dim G-\dim T<\dim G$ (see Theorem 6.11 of \cite{steinberg_1965__25__49_0}).

Therefore, using Corollary \ref{cor:monicsmrs}, we obtain that the sequence $\{C_n(G, G\sslash G)\}_n$ is s.m.r.s.
\end{proof}

In particular, by Theorem \ref{thm:smrsimpliesepolystability}, the configuration spaces of orbits $\{C_n(G, G\sslash G)\}_n$ satisfy representation stability of E-polynomials.
% (see \cite{calleja2024configuration} for explicit computations). 

\subsection{Varieties of independent vectors}
Let $l\geq 2$. Consider $\aA^l$ with the $\GG_m$ action given by scaling $t.(x_1, ..., x_l)=(tx_1, ..., tx_l)$. This provides the quotient map $\aA^l\setminus \{0\}\to \pP^{l-1}$. The configuration space of fibers $C_n(\aA^l\setminus \{0\}, \pP^{l-1})$ is the variety of tuples $v_1,...,v_n\in \aA^l$ so that $v_i$ and $v_j$ are all linearly independent.

Using Corollary \ref{cor:monicsmrs}, we obtain that these configuration spaces satisfy s.m.r.s and, thus, satisfy representation stability of E-polynomials.

\begin{coro}
    The sequence of varieties 
    \[\{(v_1,...,v_n)\in (\aA^l)^n:v_i\mbox{ and }v_j \mbox{ are linearly independent }\forall i\ne j\}\] satisfies s.m.r.s.\qed
\end{coro}

\subsection{Polynomial configuration spaces}
Let $f\in \C[x]$ be a non-constant polynomial giving a map $f:\aA^1\to \aA^1$. Consider the configuration spaces of fibers $C_n(\aA^1, \aA^1)$ corresponding to the map $f$.

While $[\aA^1]$ is the Lefschetz motive, the virtual class of the configuration spaces of fibers $C_n(\aA^1, \aA^1)$ is not in general generated by the Lefschetz motive (see the example below).

\begin{ex}\label{ex:notlefschetz}
    Consider $f=x^4-x$. Then, 
    \[C_2(\aA^1, \aA^1)=\{(x,y)\in \C^2: x^4-x\ne y^4-y\}.\]
    Thus,
    \[[C_2(\aA^1, \aA^1)]=q^2-[\{(x,y)\in \C^2|x^4-x=y^4-y\}].\]
    Furthermore,
    \[x^4-y^4-(x-y)=(x-y)(x^3+x^2y+xy^2+y^3-1).\]
    The polynomial $x-y$ cuts out a line in $\aA^2$, and the polynomial $x^3+x^2y+xy^2+y^3-1$ cuts out an affine smooth elliptic curve from $\aA^2$. Therefore,
    \[[C_2(\aA^1, \aA^1)]=q^2-([E]+q-6)\]
    where $E$ is the smooth projectivization of the elliptic curve above, and the 6 comes from the intersection of the elliptic curve and the line $Z(x-y)$ (contributing 3 points) and from the points of $E$ at infinity (contributing another 3 points).
\end{ex}

However, using Corollary \ref{cor:monicsmrs}, we obtain that these configuration spaces satisfy s.m.r.s and, thus, satisfy representation stability of E-polynomials as well.

\begin{coro}
    Let $f:\aA^1\to \aA^1$ be a non-constant polynomial. The sequence of varieties $\{C_n(\aA^1, \aA^1)\}_n$ satisfies s.m.r.s.\qed
\end{coro}

\section{AI Declaration}
The authors used ChatGPT for editing, reviewing, writing and proofreading. All major ideas are of the authors and the authors claim responsibility for the correctness of this article.

\bibliographystyle{abbrv}
\bibliography{mybibliography}
\end{document}